\documentclass[10pt]{article}

\usepackage{amsmath,amssymb,amsthm,mathtools}
\usepackage{mathrsfs}
\usepackage{xcolor}
\usepackage{graphicx}
\usepackage{tikz}
\usetikzlibrary{calc,arrows.meta}
\usepackage{bm}
\usepackage{url}
\usepackage{cite}
\usepackage[top=0.5in,bottom=1in,left=1.2in,right=1.2in,includehead]{geometry}
\usepackage[hidelinks]{hyperref}
\hypersetup{pdftitle={A symmetrized B2 Bailey lemma and Rogers--Ramanujan-type identities},pdfauthor={Xiangyu Ding; Lisa Hui Sun}}
\numberwithin{equation}{section}

\theoremstyle{plain}
\newtheorem{thm}{Theorem}[section]
\newtheorem{lem}[thm]{Lemma}
\newtheorem{prop}[thm]{Proposition}
\newtheorem{cor}[thm]{Corollary}
\newtheorem{conj}[thm]{Conjecture}

\theoremstyle{definition}
\newtheorem{definition}[thm]{Definition}

\theoremstyle{definition}

\theoremstyle{remark}

\newcommand{\qhyp}[5]{
	{_{#1}\phi_{#2}}\bigg(\genfrac{}{}{0pt}{}{#3}{#4};#5\bigg)}
\allowdisplaybreaks[4]

\begin{document}
	\begin{center}
		{\Large \bf {A symmetrized $B_2$ Bailey lemma and Rogers--Ramanujan-type identities}}
		\vskip 6mm
		{Xiangyu Ding$^a$,  Lisa Hui Sun$^b$
			\\[2mm]
			Center for Combinatorics, LPMC, Nankai University, Tianjin 300071, P.R. China \\[2mm]
			$^a$dingmath@mail.nankai.edu.cn, $^b$sunhui@nankai.edu.cn \\[2mm]}
	\end{center}
	\allowdisplaybreaks
	{\noindent \bf Abstract.}
	Motivated by the $A_2$ Bailey framework of Andrews, Schilling and
	Warnaar, we develop a complete symmetrized \(B_2\)-type Bailey machinery, comprising a \(B_2\) Bailey lemma, the associated Bailey pairs, iterated Bailey chains and Bailey lattices, which  extends the classical Bailey machinery to the root system of type \(B_2\). Its basic finite
	identity is
	\[
	\sum_{r=0}^N\sum_{\ell=0}^L
	\frac{z^r w^\ell q^{r^2-2r\ell+2\ell^2}}
	{(q;q)_{N-r}(q^2;q^2)_{L-\ell}}
	\Psi_{r,\ell}(z,w;q)
	=\Psi_{N,L}(z,w;q).
	\]
	Here the \(\Psi_{N,L}\) are rational functions of \(z,w,q\) with \(\Psi_{0,0}=1\).
	We construct two initial Bailey pairs and use a normalized spinor
	character of $V_{B_2}(a\omega_{\mathrm{sp}})$, together with  the Jacobi triple product identity and
	the Macdonald identities, to derive families of Rogers--Ramanujan-type
	identities with theta evaluations of type $A_1$  and $D_2$.  Consequently, we obtain  two families of  Rogers--Ramanujan-type identities with modulus \(4k+6\), which lead to new 
	multisum expressions for both principally specialized $A_1^{(1)}$ characters and two cases of CMPP partition conjectures  proposed by Capparelli, Meurman,  Primc, and  Primc.
	
	
	
	\allowdisplaybreaks
	
	\section{Introduction}
	
	The two classical Rogers--Ramanujan identities  \cite{Rogers1894,Rogers1917,RR1919} 
	\begin{align*}
		&\quad1 + \sum_{n=1}^\infty \frac{q^{n^2}}{(1-q)(1-q^2)\cdots(1-q^n)} = \prod_{n=1}^\infty \frac{1}{(1-q^{5n-1})(1-q^{5n-4})},\\
		&\quad1 + \sum_{n=1}^\infty \frac{q^{n(n+1)}}{(1-q)(1-q^2)\cdots(1-q^n)} = \prod_{n=1}^\infty \frac{1}{(1-q^{5n-2})(1-q^{5n-3})},
	\end{align*}
	have  nice partition-theoretic interpretations \cite{Partitions,Macmahon1916,Schur} and also reveal deep structural connections across partition theory and  representation theory \cite{Lepowsky1978,Lepowsky1981,LW1982interpretation,Lepowsky1982,JL1985,MP1987}. Recall that a partition of a nonnegative integer \(n\) is a finite nonincreasing sequence of positive integers summing to $n$.  Let \(i\in\{1,2\}\) and denote by \(A_{2,i}(n)\) the number of partitions of \(n\) such that the difference between consecutive parts is at least \(2\) and the part \(1\) occurs at most \(i-1\) times, and  by \(B_{2,i}(n)\)   the number of partitions of \(n\) into parts congruent to  \(\pm(2+i)\pmod 5\). Schur \cite{Schur} and  MacMahon \cite{Macmahon1916} showed that the Rogers--Ramanujan identities assert that \(A_{2,i}(n)=B_{2,i}(n)\).
	
	Gordon \cite{gordon1961combinatorial} later extended these identities to arbitrary odd moduli.
	Andrews \cite{Andrews1974} derived the analytic odd-modulus extension of Gordon's
	identities, and Bressoud  \cite{bressoud1980analytic} established the even-modulus
	counterpart. These results were then
	written as the following uniform identity: 
	\begin{align}\label{AGB}
		&	\sum_{s_1 \geq \cdots \geq s_k \geq 0}
		\frac{q^{s_1^2 + \cdots + s_k^2 + s_{a+1} + \cdots + s_k}}
		{(q; q)_{s_1 - s_2} \cdots (q; q)_{s_{k-1} - s_k}
			(q^{2-\sigma}; q^{2-\sigma})_{s_k}} =\frac{(q^{a+1},q^{K-a-1},q^K; q^K)_\infty}
		{(q; q)_\infty},
	\end{align}
	where $k\ge1$, 
	$0\le a\le k$,  $\sigma\in\{0,1\}$, and  $K:=2k+2+\sigma$. Identities in the above form are then called Andrews--Gordon--Bressoud (AGB) type identities, see, for example,   \cite{agarwal1987bailey, Partitions, 50year}. Andrews interpreted the multisum in \eqref{AGB} using Durfee
	dissections \cite{Andrews1979}, other partition-theoretic interpretations
	were given by Warnaar  \cite{Warnaar1997}  for the odd-modulus case,  and by
	Dousse, Jouhet, and Konan  \cite{DousseJouhetKonan2024} for more general cases. Afsharijoo, Dousse, Jouhet, and Mourtada \cite{AFSHARIJOO2023108946} showed that this multisum also arises naturally in a commutative algebraic framework involving graded quotient rings, thereby leading to new companions to the classical AGB identities.
	
	For fixed $\sigma\in\{0,1\}$, let $\chi_{a,\sigma}^{k-1}(q)$  denote both sides of \eqref{AGB}. These functions are closely related to specialized characters of affine Lie algebras. Let \(\mathfrak{g}\) be an affine Lie algebra with simple roots indexed by
	\(0, 1,\ldots,r\), and let \(\mathfrak{h}\) and \(\mathfrak{h}^*\) denote its
	Cartan subalgebra and its dual, respectively.  Let \(\alpha_0, \alpha_1, \ldots,\alpha_r\) be the simple roots, \(\alpha_0^\vee, \alpha_1^\vee, \ldots,\alpha_r^\vee\) be the simple coroots, and \(\Lambda_0,\ldots,\Lambda_r\) be the fundamental weights. Let \(\delta\) denote the null root. The fundamental weights satisfy \(\langle\alpha_i^\vee,\Lambda_j\rangle=\delta_{ij}\), see Kac \cite{Kac1990}.
	
	We write \(P_+\) for the set of dominant integral weights of \(\mathfrak{g}\) and \(P_+^d\) for those of level \(d\). For \(\lambda\in P_+\), let \(L(\lambda)\) denote the standard \(\mathfrak{g}\)-module of highest weight \(\lambda\) and write
	\[
	L(\lambda)=\bigoplus_{\mu\in\mathfrak{h}^*}V_\mu
	\]
	for its weight-space decomposition. The character of \(L(\lambda)\) is then defined by
	\[
	\operatorname{ch}L(\lambda):=\sum_{\mu\in\mathfrak{h}^*}\dim(V_\mu)e^\mu.
	\]
	We also let $e^{-\lambda}\operatorname{ch}L(\lambda)$ be the modified character. Then
	\[
	e^{-\lambda}\operatorname{ch}L(\lambda)\in \mathbb{Z}[[e^{-\alpha_0},e^{-\alpha_1}, \dots,e^{-\alpha_r}]],
	\]
	since \(\dim V_\mu=0\) whenever \(\lambda-\mu\) is not a nonnegative integral linear combination of simple roots.
	
	Let \(W\) be the Weyl group of \(\mathfrak{g}\), and let \(\rho\) be the Weyl vector, defined by
	\(\langle \alpha_i^\vee,\rho\rangle=1 \) for \(i=0,1,\dots,r.\)
	Then the Weyl--Kac character formula \cite{Kac1978,Kac1990} gives
	\[
	\operatorname{ch}L(\lambda)
	=
	\frac{\sum_{w\in W}\operatorname{sgn}(w)e^{w(\lambda+\rho)-\rho}}
	{\prod_{\alpha>0}(1-e^{-\alpha})^{\operatorname{mult}(\alpha)}}.
	\]
	The denominator product runs over the positive roots of \(\mathfrak{g}\), with multiplicity \(\operatorname{mult}(\alpha)\).	 
	
	Lepowsky and Wilson gave a Lie-theoretic interpretation of Rogers--Ramanujan-type identities and then proved them	\cite{Lepowsky1981,LW1982interpretation,Lepowsky1982,JL1985}. Lepowsky and Milne also related the product side
	of the AGB identities to principal specializations of modified
	$A_1^{(1)}$ characters \cite{Lepowsky1978}. In the notation of
	\eqref{AGB}, this relation can be written as 
	\begin{align}\label{eq:chi-F}
		e^{-\lambda} \operatorname{ch} L(\lambda)\big|_{(e^{-\alpha_0}, e^{-\alpha_1}) \mapsto (q,q)} =  (-q; q)_\infty  \cdot  \chi_{a,\sigma}^{k-1}(q),
	\end{align}
	where  \(\lambda = (2k+\sigma-a)\Lambda_0+a\Lambda_1\in P_+^{2k+\sigma} \).  Later, Meurman and Primc \cite{MP1987} gave a Lie-theoretic proof of all moduli of the Andrews--Gordon identities by studying higher  level
	standard modules of $A_{1}^{(1)}$.
	
	Griffin, Ono and Warnaar \cite{GOW2016} used a non-principal specialization
	of characters of \(A_2^{(2)}\)  standard modules. For example, with the indexing of
	\eqref{AGB} and \(\sigma=1\), they gave the specialization 
	\[
	e^{-\lambda}\operatorname{ch}L(\lambda)
	\big|_{(e^{-\alpha_0},e^{-\alpha_1})\mapsto(-1,q)}
	=\chi_{a,1}^{k-1}(q),
	\]
	where \(
	\lambda=2(k-a)\Lambda_0+a\Lambda_1\in P_+^{2k}\). Here the fundamental weights have levels \(1\) and \(2\), respectively, refer to \cite{GOW2016}, where they also obtained other identities 	associated with \(A_{2r}^{(2)}\) for \(r>1\).
	
	The Bailey lemma provides a systematic  analytic mechanism for producing
	multisums of AGB type identities from an initial Bailey pair \cite{Bailey1949,50year}. Andrews, Schilling and Warnaar introduced an
	\(A_2\) Bailey lemma in \cite{ASW1998}, in which  the one-variable quadratic form $s^2$  in the  exponent  of $q$ is replaced by 
	\(r^2-rs+s^2 \). Warnaar's subsequent \(A_2\) Bailey tree
	extended this idea by allowing several independent lattice directions, leading
	to all moduli of \(A_2^{(1)}\) Rogers--Ramanujan-type identities \cite{Warnaar2024}. Here and in the rest of this paper, we denote 
	$\theta(z;q)=(z;q)_\infty(q/z;q)_\infty$, and $	\theta(z_1,\ldots,z_m;q)=\prod_{i=1}^m\theta(z_i;q)$.
	
	In \cite{Warnaar2024}, Warnaar confirmed   Kanade and Russell's conjecture \cite{KR2023} for a three-parameter family of Rogers--Ramanujan-type identities  by an $A_2$ Bailey tree. 
	
	\begin{thm}[{\cite[Theorem~1.2]{Warnaar2024}}]
		Let $k\ge1$ and $0\le a,b\le k$ be integers, and let
		\[ K_{1}:= 3k + \tau + 3, \qquad\tau \in \{-1, 0, 1\}. \]
		Then
		\begin{align}
			&\sum_{\substack{\lambda_1 \geq \cdots \geq \lambda_k \geq 0 \\ \mu_1 \geq \cdots \geq \mu_k \geq 0}}
			\frac{1 - q^{\lambda_a + \mu_b + 1}}{1 - q} \cdot
			\frac{q^{\sum_{i=1}^k (\lambda_i^2 - \lambda_i \mu_i + \mu_i^2)+ \sum_{i=a+1}^k \lambda_i + \sum_{i=b+1}^k \mu_i} }
			{\prod_{i=1}^{k-1} (q; q)_{\lambda_i - \lambda_{i+1}} (q; q)_{\mu_i - \mu_{i+1}}}  \label{eq:Warnaar-A2}\\
			&  \times
			\frac{q^{\tau(\tau-1)\lambda_{k}\mu_{k}}}{(q;q)_{\lambda_{k}+\mu_{k}}(q^2;q)_{\lambda_{k}+\mu_{k}}}
			\begin{bmatrix} \lambda_{k}+\mu_{k} \\ \lambda_{k} \end{bmatrix}_p
			=\frac{(q^{K_{1}}; q^{K_{1}})_\infty^2}{(q; q)_\infty^3} \, \theta(q^{a+1}, q^{b+1}, q^{a+b+2}; q^{K_{1}}),\notag
		\end{align}
		where   $  q^{\lambda_0} = q^{\mu_0} := 0$, $p=q$ if $\tau^2=1$, $p=q^3$ if $\tau =0$.
	\end{thm}
	For $3\nmid K_1$, multiplying  both sides of the above identity by $q^{h_{a,b}-c/24}(q;q)_\infty$ gives a character
	$\chi_{a,b}^{K_1}(q)$ of the $W_3(3,K_1)$ vertex operator algebra, where
	$c=-2(K_1-4)(4K_1-9)/K_1$
	\cite{FL1988,Warnaar2024,Zam1985}. That is
	\[
	\chi_{a,b}^{K_1}(q) = q^{h_{a,b} - c/24} \frac{(q^{K_1}; q^{K_1})_\infty^2}{(q; q)_\infty^2} \theta(q^{a+1}, q^{b+1}, q^{a+b+2}; q^{K_1}),
	\]
	where \(a\), \(b\), and \(K_1\) are nonnegative integers such that \({K_1}\ge 5\), \(3\nmid {K_1}\), \(a+b\le {K_1}-3\), and  $h_{a,b}=(a^2+ab+b^2-(K_1-3)(a+b))/K_1$ is the conformal weight.   Warnaar's \(A_2\) Bailey tree also implies the \(A_2\) Andrews--Gordon identities \cite{Warnaar2024}, and their cylindric-partition interpretation was discussed in \cite{Warnaar2023}. 
	
	Unlike the classical AGB identity, for which the sum side  contains only one family of variables \(\{s_k\}_{k\geq 1}\),  the \(A_2\) Bailey lemma involves two interacting families of variables. For the product side, the corresponding theta products of \eqref{AGB} and  \eqref{eq:Warnaar-A2} are naturally governed
	by \(A_1\)- and \(A_2\)-type Macdonald identities, respectively.   
	
	On the other hand, 
	Capparelli, Meurman, Primc and Primc \cite{CMPP} further generalized Gordon's partition theorem combinatorially and proposed a series of conjectures on colored partitions.
	Russell \cite{Russell2023} obtained bivariate generating functions for their level-one
	cases and related them to identities due to Jing, Misra, and Savage
	\cite{Russell2023}.
	Kanade, Russell, Tsuchioka and Warnaar  \cite{2024Remark} related these conjectures to
	non-standard specializations of standard modules for \(A_{2n}^{(2)}\) and
	\(D_{n+1}^{(2)}\), and formulated several Rogers--Ramanujan-type conjectures
	with two families of sum variables. For $k\ge1$, two of the conjectural
	sum--product identities after   \cite[Conjecture~4.9]{2024Remark}
	are	
	\begin{subequations}
		\label{eq:CMPPconj}
		\begin{align}
			&\sum_{\substack{r_1 \geq\dots\geq r_k \geq 0\\ s_k\geq \dots\geq  s_1 \geq 0}} \prod_{i=1}^k
			\frac{q^{(r_i + s_i)^2 + s_i^2 + s_i}}{(q; q)_{r_i - r_{i+1}}(q^2; q^2)_{s_i - s_{i-1}}}
			= \frac{(q, q^{k+1}, q^{k+2}; q^{k+2})_\infty}{(q; q^2)_\infty (q; q)_\infty},\label{eq:CMPPconj:1}\\
			&\sum_{\substack{r_1 \geq\dots\geq r_k \geq 0\\ s_k\geq \dots\geq  s_1 \geq 0}} \prod_{i=1}^k \frac{q^{(r_i + s_i)^2 + s_i^2 + r_i + 2s_i}}{(q; q)_{r_i - r_{i + 1}}(q^2; q^2)_{s_i - s_{i - 1}}} = \frac{(q, q^2, q^{2k+2}, q^{2k+3}, q^{2k+4}, q^{2k+4};q^{2k+4})_{\infty}}{(q^2; q^2)_{\infty}(q; q)_{\infty}},\label{eq:CMPPconj:2}
		\end{align}
		where \(r_{k+1}=s_0=0\).
	\end{subequations}

	In this paper, we use the following realization of the \( B_2 \) root system \cite{Humphreys}. Let
	\[
	E = \mathbb{R}e_1 \oplus \mathbb{R}e_2
	\]
	with standard inner product \((\cdot,\cdot):E\times E\to\mathbb R\), and write the root system
	\[
	\Phi(B_2) = \{\pm e_1, \pm e_2, \pm e_1 \pm e_2\}.
	\]
	Then
	$(e_1,e_1)= (e_2,e_2)=1$ and $ (\pm e_1\pm e_2,\pm e_1\pm e_2)=2.$
	Choose the short simple root \(\alpha_1=e_2\) and the long simple root \(\alpha_2=e_1-e_2\). The corresponding Cartan matrix is
	\[ 	B = (a_{ij}), \quad a_{ij} = \frac{2(\alpha_i, \alpha_j)}{(\alpha_i, \alpha_i)}. \]
	Then $	B = \begin{pmatrix} 2 & -2 \\ -1 & 2 \end{pmatrix}.	$
	To symmetrize the Cartan matrix, set $D:= \text{diag}(d_1, d_2),$ where $d_i = {(\alpha_i, \alpha_i)}$. Then
	\[ 	DB=  \begin{pmatrix} 2 & -2 \\ -2 & 4 \end{pmatrix}, \]
	which is twice the Gram matrix of the simple roots
	\cite{Humphreys,Kac1990}. 
	%Indeed,
	%\[
	% ((\alpha_i,\alpha_j))_{i,j=1}^2
	% =\begin{pmatrix}1&-1\\-1&2\end{pmatrix}.
	%\]
	The associated symmetrized quadratic form is
	$$x_1^2 - 2x_1x_2 + 2x_2^2 = \frac{1}{2}  x^T DBx.$$
	Equivalently, if
	\[
	r\alpha_1+\ell\alpha_2=\ell e_1+(r-\ell)e_2,
	\]
	then
	\[
	\|r\alpha_1+\ell\alpha_2\|^2
	=
	(r-\ell)^2+\ell^2
	=
	r^2-2r\ell+2\ell^2,
	\]
	which is the quadratic form associated with the symmetrized Cartan matrix of type \(B_2\).
	%	 This
	%	also explains the natural change of variables
	%	\[
	%	u=r-\ell,\qquad v=\ell,
	%	\]
	%	which will be used to define the shifted functions \(\Psi_{N,L;u,v}\). 
	In what follows, we shall refer to this quadratic form simply as the \(B_2\) quadratic form.
	
	In contrast with the \(A_2\) Bailey lemma, in which 
	the interaction is governed by \(r^2-rs+s^2\), the present construction
	distinguishes the two root lengths of \(B_2\).  The resulting
	$B_2$ Bailey chains and lattices can then be iterated from suitable Bailey pairs to produce
	$B_2$ Rogers--Ramanujan-type identities.
	
	Let \(\chi(A)=1\) if the assertion \(A\) is true and
	\(\chi(A)=0\) otherwise. We can now state the first family of Rogers--Ramanujan-type
	identities associated with the $B_2$ quadratic form.
	
	\begin{thm}\label{thm:Wk}
		Let \(k\ge1\) and \(0\le a\le k\) be integers, and   $z,w\in\mathbb C^\times$ satisfy $z^2w=q^2$, then 
		\begin{align}\label{eq:Wk}
			& 				\sum_{\substack{\lambda_1\ge\cdots\ge \lambda_k\ge0\\ \mu_1\ge\cdots\ge \mu_k\ge0}}
			\frac{z^{\sum_{i=1}^{k }\lambda_i}w^{\sum_{i=1}^{k }\mu_i}
				q^{\sum_{i=1}^{k }(\lambda_i^2-2\lambda_i\mu_i+2\mu_i^2) } }{\prod_{i=1}^{k-1} (q;q)_{\lambda_i-\lambda_{i+1}}(q^2;q^2)_{\mu_i-\mu_{i+1}}}\notag\\
			&\qquad \times
			\frac{(zwq^{2\mu_k+1};q)_{\lambda_k}    \left(q^{-S_{a}}-\chi(a\geq1)z(1+w)q^{-S_{a-1}}+\chi(a\geq2)z^2wq^{-S_{a-2}}\right) }
			{(q,zq,zwq;q)_{\lambda_k}(q^2,wq^2;q^2)_{\mu_k}}\notag\\
			&\quad =\frac{(q^{2a+2},q^{4k+4-2a},q^{4k+6};q^{4k+6})_\infty}
			{(zq,zwq;q)_\infty(q^2, wq^2;q^2)_\infty},
		\end{align}
		where   \(S_m=\lambda_1+\cdots+\lambda_m\) for \(1\le m\le k\), and \(S_m=0\) otherwise.
		
	\end{thm}
	Note that the right-hand side of the above identity is a single \(A_1\)-type theta product.  When \(z=1\), it gives a multisum
	expression for a principally specialized \(A_1^{(1)}\)-character.
	
	\begin{cor}\label{cor:A1-specialization}
		Let \(k\ge1\) and \(0\le a\le k\) be integers, and set
		\(\lambda=(2k+1-a)\Lambda_0+a\Lambda_1\in P_+^{2k+1}\).
		Then
		\begin{align*}
			\left.e^{-\lambda}\operatorname{ch}L(\lambda)
			\right|_{e^{-\alpha_0}=e^{-\alpha_1}=q^2}
			=& 
			(q,q^3;q)_\infty(-q^2,q^4;q^2)_\infty 
			\sum_{\substack{
					\lambda_1\ge\cdots\ge\lambda_k\ge0\\
					\mu_1\ge\cdots\ge\mu_k\ge0}}
			\frac{
				q^{\sum_{i=1}^{k}
					(\lambda_i^2-2\lambda_i\mu_i+2\mu_i^2+2\mu_i)}
			}{
				\prod_{i=1}^{k-1}
				(q;q)_{\lambda_i-\lambda_{i+1}}
				(q^2;q^2)_{\mu_i-\mu_{i+1}}
			}
			\\[5pt]
			& \times
			\frac{
				(q^{2\mu_k+3};q)_{\lambda_k}
				\left(
				q^{-S_a}
				-\chi(a\ge1)(1+q^2)q^{-S_{a-1}}
				+\chi(a\ge2)q^{2-S_{a-2}}
				\right)
			}{
				(q,q,q^3;q)_{\lambda_k}
				(q^2,q^4;q^2)_{\mu_k}
			},
		\end{align*}
		where \(S_m\) is the same as given in Theorem \ref{thm:Wk}.
	\end{cor}
	%The normalization and the level are checked in
	%Section~\ref{subsec:char-specializations}.
	
	For nonnegative integers $N,L$, we denote 	
	\begin{equation}\label{eq:RClosed}
		\mathcal R_{N,L}(z,w)
		:=\frac{(z^2wq^{2N+1};q^2)_L}
		{(q,zq;q)_N(q^2;q^2)_L(zwq;q)_{2L}}.
	\end{equation}
	Actually, $\mathcal R_{N,L}(z,w)$ is the $\beta$-component of a
	$B_2$ Bailey pair $(\alpha_{u,v}(z,w;q),\beta_{N,L}(z,w;q))$ that will be constructed in Theorem~\ref{thm:two-index-pair}.
	Iterating this pair gives the second family of $B_2$ Rogers--Ramanujan-type identities.
	
	\begin{thm}\label{thm:2dim-result}
		Let \(k\ge1\) and \(0\le a\le k\) be integers, and let \(z\in\mathbb C\) satisfy \(z^2=1\), then
		\begin{align}\label{eq:2dim-result}
			&
			\sum_{\substack{\lambda_1\ge\cdots\ge \lambda_k\ge0\\
					\mu_1\ge\cdots\ge \mu_k\ge0}}
			\frac{
				z^{\sum_{i=1}^{k}\lambda_i}q^{\sum_{i=1}^{k }(\lambda_i^2-2\lambda_i\mu_i+2\mu_i^2)-\sum_{i=1}^{a}\lambda_i  +2\sum_{i=1}^{k}\mu_i} (q^{2\lambda_k+3};q^2)_{\mu_k} }{\prod_{i=1}^{k-1 } (q;q)_{\lambda_i-\lambda_{i+1}}(q^2;q^2)_{\mu_i-\mu_{i+1}} \cdot (q,zq;q)_{\lambda_k} (q^2;q^2)_{\mu_k}(zq^3;q)_{2\mu_k} } 
			\notag	\\
			&\qquad\qquad =\frac{(q^{4k+6};q^{4k+6})_{\infty}^2}{(zq,zq^3;q)_{\infty}(q^2;q^2)_{\infty}^2}\sum_{r=0}^{a} z^r \theta(q^{2a-2r+2},q^{2r+2};q^{4k+6}).
		\end{align}
	\end{thm}
	
	The finite convolution of two \(A_1\)-theta
	products on the right-hand side of \eqref{eq:2dim-result}
	comes from the character expansion proved in Proposition~\ref{prop:spinor-E}.
	The corresponding finite-dimensional branching rule is
	\[
	V_{B_2}(a\omega_{\mathrm{sp}})\mathord\downarrow_{D_2=A_1\oplus A_1}
	\cong\bigoplus_{r=0}^{a}U_{a-r}\boxtimes U_r,
	\]
	where \(U_m\cong\operatorname{Sym}^m(\mathbb C^2)\) is the irreducible
	\(A_1\)-module of highest weight \(m\). Section~\ref{subsec:spinor}
	explains how its normalized character enters the two theta evaluations.
	
	The following special cases are obtained by setting \(a=0\) in \eqref{eq:Wk}, and  by setting \(z=1\) and \(a=0,1\)  in \eqref{eq:2dim-result}, respectively.
	
	\begin{subequations}
		\label{eq:01}
		\begin{align}
			& 				\sum_{\substack{\lambda_1\ge\cdots\ge \lambda_k\ge0\\ \mu_1\ge\cdots\ge \mu_k\ge0}}
			\frac{z^{\sum_{i=1}^{k }\lambda_i}w^{\sum_{i=1}^{k }\mu_i}
				q^{\sum_{i=1}^{k }(\lambda_i^2-2\lambda_i\mu_i+2\mu_i^2)  } }{\prod_{i=1}^{k-1} (q;q)_{\lambda_i-\lambda_{i+1}}(q^2;q^2)_{\mu_i-\mu_{i+1}}}
			\frac{(zwq^{2\mu_k+1};q)_{\lambda_k}     }
			{(q,zq,zwq;q)_{\lambda_k}(q^2,wq^2;q^2)_{\mu_k}}\notag\\
			&\quad =\frac{(q^2,q^{4k+4},q^{4k+6};q^{4k+6})_\infty}
			{(zq,zwq;q)_\infty(wq^2;q^2)_\infty(q^2;q^2)_\infty}\label{eq:01:1}, \qquad \qquad \qquad \text{with } z^2w=q^2, \\[8pt]
			&
			\sum_{\substack{\lambda_1\ge\cdots\ge \lambda_k\ge0\\
					\mu_1\ge\cdots\ge \mu_k\ge0}}
			\frac{
				q^{\sum_{i=1}^{k }(\lambda_i^2-2\lambda_i\mu_i+2\mu_i^2)+2\sum_{i=1}^{k}\mu_i- \sum_{i=1}^{\sigma}\lambda_i}    }{\prod_{i=1}^{k-1} (q;q)_{\lambda_i-\lambda_{i+1}}(q^2;q^2)_{\mu_i-\mu_{i+1}}    }	\frac{( q^{2\mu_k+3};q)_{\lambda_k}(  q^{2\lambda_k+3};q^2)_{\mu_k}   }
			{(q, q, q^3;q)_{\lambda_k}(q^2;q^2)_{\mu_k}( q^{\lambda_k+3};q)_{2{\mu_k}}}  \notag\\
			&\quad 	=\frac{(1+\sigma)(q^{2},q^{4k+4},q^{4k+6},q^{2\sigma+2},q^{4k+4-2\sigma},q^{4k+6};q^{4k+6})_\infty}
			{( q, q^3;q)_\infty (q^2;q^2)_\infty^2}\label{eq:01:2},
		\end{align}
		where \(\sigma\in\{0,1\}\).
	\end{subequations}
	Note that both of the right-hand sides of \eqref{eq:CMPPconj:1} and \eqref{eq:01:1} contain a single theta function, while  both
	\eqref{eq:CMPPconj:2} and \eqref{eq:01:2} are naturally related to the
	\(D_2^{(1)}\) Macdonald identity.

	This paper is organized as follows. Section~\ref{pre} introduces some basic notation and summation formulas in $q$-series. In 
	Section~\ref{chap:core}, we are mainly concerned with establishing the $B_2$ Bailey lemma, and the corresponding chain and 
	lattice transformations.  Section~\ref{chap:root} is dedicated to constructing  two initial $B_2$
	Bailey pairs and identifying the polynomial needed for their limits with a
	normalized spinor character.  Section~\ref{chap:results} then proves the two main
	families of Rogers--Ramanujan-type identities and gives new combinatorial expressions of the principal specialization formula for  \(A_1^{(1)}\) . In Section~\ref{chap:application},  we discussed the applications of our main results in studying the  CMPP partition conjectures
	for types $\mathcal A$ and $\mathcal C$.
	
	\subsection*{Methodology}
We iterate the \(B_2\) Bailey chain and lattice starting from two initial pairs and evaluate the limiting sums using the normalized spinor character and Macdonald identities.
	OpenAI ChatGPT (GPT 5.4 pro) was used to assist with calculations for the nondiagonal Bailey pair in Theorem~\ref{thm:two-index-pair} and the application of the spinor character polynomial.

	\section{Preliminaries}\label{pre}
	
	For a positive integer \(n\), its partition is a finite sequence
	\(\pi=(\pi_1,\ldots,\pi_t)\) of positive integers with
	\(\pi_1\ge\cdots\ge\pi_t\) and \(|\pi|:=\pi_1+\cdots+\pi_t=n\).
	Its length is \(\ell(\pi)=t\). The empty partition has size and length zero.
	We set \(\pi_j=0\) for \(j>t\). The conjugate partition \(\pi'\) has parts \(\pi'_i=\#\{j:\pi_j\ge i\}\).
	
	Throughout this paper, we assume that  \(0<|q|<1\), and parameters in quotients are chosen so that the denominators do not vanish, with removable singularities interpreted by limits.
	Following \cite{Basic}, the \(q\)-shifted factorial is defined as 
	\[
	(a)_n=(a;q)_n=\begin{cases}
		1, & \text{\it if $n=0$}, \\[2mm]
		(1-a)(1-aq)\cdots(1-aq^{n-1}), & \text{\it if $n\geq 1$}.
	\end{cases}
	\]
	The infinite product is denoted by
	\[
	(a)_\infty=(a;q)_\infty=\prod_{n=0}^\infty (1-aq^n).
	\]
	We also use the compact notation
	\begin{align*}
		(a_1,a_2,\dots,a_m;q)_n&=(a_1;q)_n(a_2;q)_n \cdots(a_m;q)_n 
	\end{align*}
	for \(n\in\mathbb Z_{\ge0}\cup\{\infty\}\).
	A reciprocal $q$-factorial \(1/(q;q)_n\) is understood to be zero when \(n<0\).   For a  negative index, we define  
	\begin{align*}
		&(a ; q)_{-n}:=\frac{1}{\left(a q^{-n} ; q\right)_n}=\frac{(-q / a)^n q^{\binom{n}{2}}}{(q / a ; q)_n}, \quad n \in \mathbb{Z}_{>0}.
	\end{align*}
	The Gaussian polynomials, or $q$-binomial coefficients, are defined for integers $n\ge0$ and $k$ by
	\[
	\begin{bmatrix}n\\k\end{bmatrix} =
	\left\{
	\begin{array}{ll}
		\dfrac{(q;q)_n}
		{(q;q)_k(q;q)_{n-k}}, & \hbox{if $0\leq k\leq n$,}\\
		0, & \hbox{otherwise},\\
	\end{array}
	\right.
	\]
	for which replacing \(q\) by \(q^t\) gives \(\begin{bmatrix}n\\k\end{bmatrix}_{q^t}\).
	
	In the notation of \cite{Basic}, the basic hypergeometric series is
	\[
	\qhyp{r}{s}{a_1,a_2,\dots,a_r}{b_1,b_2,\dots,b_s}{q,x}
	=\sum_{n=0}^{\infty}\frac{(a_1,a_2,\dots,a_r;q)_n}
	{(q,b_1,\dots,b_s;q)_n} \Big[(-1)^n q^{\binom{n}{2}}\Big]^{1+s-r} x^n.
	\]
	The bilateral basic hypergeometric series is defined by  
	\begin{align*}
		{}_r\psi_s
		\left(\begin{matrix} a_1, a_2, \dots, a_r \\ b_1, b_2, \dots, b_s \end{matrix}; q, x \right)
		=\sum_{n=-\infty}^{\infty}\frac{(a_1,a_2,\dots,a_r;q)_n}
		{(b_1,\dots,b_s;q)_n}\Big[(-1)^n q^{\binom{n}{2}}\Big]^{s-r} x^n.
	\end{align*}

	The following classical summation  and transformation formulas on basic hypergeometric series can be found in   \cite{Basic}. 
	The \(q\)-Gauss sum \cite[II.8]{Basic} is given by 
	\begin{equation}\label{qGausssum}
		{}_2\phi_1 \left( \begin{array}{c} a, \, b  \\ c \end{array} ; \, q, \, \frac{c}{ab} \right)
		= \frac{(c/a,c/b;q)_\infty}{(c,c/ab;q)_\infty}.
	\end{equation}
	
	If \(|de/(abc)|<1\) and \(|e/a|<1\), then \cite[III.9]{Basic} states that 
	\begin{align}\label{eq:3phi2}
		{}_3\phi_2 \left[ \begin{array}{c} a, \, b, \, c \\ d, \, e \end{array} ; \, q, \, \frac{de}{abc} \right]
		= \frac{(e/a, \, de/bc; \, q)_{\infty}}{(e, \, de/abc; \, q)_{\infty}} \, {}_3\phi_2 \left[ \begin{array}{c} a, \, d/b, \, d/c \\ d, \, de/bc \end{array} ; \, q, \, \frac{e}{a} \right] .
	\end{align}
	For an integer \(k\ge0\), Jackson's terminating very-well-poised \({}_6\phi_5\) summation reads \cite[II.21]{Basic}
	\begin{align}\label{eq:Jackson}
		{}_6\phi_5\left[
		\begin{matrix}
			a,\ q\sqrt a,\ -q\sqrt a,\ b,\ c,\ q^{-k}\\
			\sqrt a,\ -\sqrt a,\ aq/b,\ aq/c,\ aq^{k+1}
		\end{matrix};q,\frac{aq^{k+1}}{bc}\right]
		=
		\frac{(aq,aq/bc;q)_k}{(aq/b,aq/c;q)_k}.
	\end{align}
	The standard abbreviation for the above series is   
	\[
	{}_6W_5(a;b,c,d;q,z)
	=
	{}_6\phi_5\left[
	\begin{matrix}
		a,q\sqrt a,-q\sqrt a,b,c,d\\
		\sqrt a,-\sqrt a,aq/b,aq/c,aq/d
	\end{matrix}
	;q,z
	\right].
	\]
	Bailey's very-well-poised \({}_6\psi_6\) summation for $|qa^2/(bcde)|<1$ is  \cite[II.33]{Basic} 
	\begin{align}\label{6psi6}
		\begin{aligned}
			& { }_6 \psi_6\left[\begin{array}{cccccc}
				q a^{\frac{1}{2}}, & -q a^{\frac{1}{2}}, & b, & c, & d,  & e, \\
				a^{\frac{1}{2}}, & -a^{\frac{1}{2}}, & a q / b, & a q / c, & a q / d,
				& a q / e\\
			\end{array} ; q, \frac{q a^2}{b c d e}\right] \\
			& =\frac{(a q, a q / b c, a q / b d, a q / b e, a q / c d, a q / c e, a q / d e, q, q / a ; q)_{\infty}}{\left(a q / b, a q / c, a q / d, a q / e, q / b, q / c, q / d, q / e, q a^2 / b c d e ; q\right)_{\infty}} .
		\end{aligned}
	\end{align}

	For \(z\ne0\), the Jacobi triple product identity is  \cite[II.28]{Basic}
	\begin{equation}\label{eq:Jacobi}
		\sum_{n\in\mathbb Z}z^nq^{n^2}
		=(-zq,-q/z,q^2;q^2)_\infty.
	\end{equation}
	It is  known that the Jacobi triple product identity corresponds to  the rank one case of the Macdonald denominator identity for \(A_n^{(1)}\) \cite{Mac1972}. In the form due to Warnaar  \cite[Eq.~(5.16)]{Warnaar2024} , the identity reads 
	\[
	\begin{aligned}
		&\sum_{\substack{m\in\mathbb Z^{n+1}\\\sum_i m_i=0}}
		\prod_{i=1}^{n+1} x_i^{({n+1}) m_i}q^{({n+1})\binom{m_i}{2}+i m_i}
		\prod_{1\le i<j\le {n+1}}\bigl(1-q^{m_i-m_j}x_i/x_j\bigr)=(q;q)_\infty^{n}\prod_{1\le i<j\le {n+1}}\theta(x_i/x_j;q).
	\end{aligned}
	\]
	Then the Jacobi triple product identity is just the special case when   \(n=1\).
	When \(n=2\), the lattice elements have the form \(m=(r,-r+t,-t)\), and
	\[
	\frac12\sum_{i=1}^3m_i^2=r^2-rt+t^2
	=\frac12\,(r,t)\begin{pmatrix}2&-1\\-1&2\end{pmatrix}\binom rt.
	\]
	Thus the quadratic part of the Macdonald exponent is \(3(r^2-rt+t^2)\), whereas the exponent in the \(A_2\) Bailey kernel of Andrews, Schilling and Warnaar \cite{ASW1998,Warnaar2024} is the Cartan quadratic form \(r^2-rt+t^2\).
	The corresponding identity of type \(D_n^{(1)}\) \cite{Mac1972} takes the following form \cite[Appendix~A]{2024Remark}.
	\begin{equation}\label{eq:Mac-D}
		\sum_{\substack{r\in\mathbb Z^n\\|r|\text{ even}}}
		\Delta_D(xq^r)\prod_{i=1}^{n}
		q^{2(n-1)\binom{r_i}{2}+(i-1)r_i}x_i^{2(n-1)r_i}
		=(q;q)_\infty^n\prod_{i<j}\theta(x_i/x_j,x_ix_j;q),
	\end{equation}
	where \(n\ge2\), \(|r|=r_1+\cdots+r_n\), and
	\(\Delta_D(x)=\prod_{i<j}(1-x_i/x_j)(1-x_ix_j)\).
	When \(n=2\), the condition \(r_1+r_2\) even is equivalent to
	\(r_1=m+d\), \(r_2=m-d\) for \(m,d\in\mathbb Z\). Thus the left-hand
	side factors as
	\begin{equation}\label{eq:Mac-2}
		\sum_{d\in\mathbb Z}q^{2d^2-d}(x_1/x_2)^{2d}
		(1-(x_1/x_2)q^{2d})\cdot
		\sum_{m\in\mathbb Z}q^{2m^2-m}(x_1x_2)^{2m}
		(1-x_1x_2q^{2m}),
	\end{equation}
	which leads to the infinite product on the  right hand side by using the Jacobi triple product identity.

	\section{\texorpdfstring{A symmetrized \(B_2\) Bailey lemma}{A symmetrized B2 Bailey lemma}}\label{chap:core}
	
	Bailey's transformation \cite{Bailey1949} gave rise to a systematic method for constructing new pairs of sequences from a given pair and generating  Rogers--Ramanujan-type identities.
	Andrews \cite[Section~4]{Andrews1984} made the iteration explicit. Applying the Bailey lemma repeatedly  with the same parameter produces a Bailey chain.
	Agarwal, Andrews and Bressoud \cite{agarwal1987bailey} allowed the parameter to change and obtained the Bailey lattice.
	In rank two, Andrews, Schilling and Warnaar \cite{ASW1998} constructed an \(A_2\) Bailey lemma, and Warnaar \cite{Warnaar2024} extended their chain to a four-parameter Bailey tree and applied it to confirm the conjecture of Kanade and Russell \cite{KR2023}.
	For type \(B_2\), the finite kernel below has factorials with bases \(q\) and \(q^2\). Its invariance identity gives the \(B_2\) Bailey chain, and a shift in parameter \(z\) gives the \(B_2\) Bailey lattice.

	We first give the definition of the $B_2$ Bailey pair.  The indices of a Bailey pair range over the cone
	\[
	\mathscr C:=\{(u,v)\in\mathbb Z^2:v\ge0,\ u+v\ge0\}.
	\]
	%	For fixed \(N,L\), the nonzero terms must satisfy \(u+v\le N\) and \(v\le L\), so the pair
	%	relation is a finite sum.
	\begin{definition}[$B_2$ Bailey pair]\label{def:B2pair}
		\leavevmode\par
		Let \(\{\alpha_{u,v}(z,w;q)\}_{u,v\in\mathbb Z}\) be supported on \(\mathscr C\), and let \(\{\beta_{N,L}(z,w;q)\}_{N,L\ge0}\) satisfy
		\[
		\beta_{N,L}(z,w;q)=\sum_{u,v\in\mathbb Z}\Psi_{N,L;u,v}(z,w;q)\alpha_{u,v}(z,w;q),
		\]
		where  	\begin{equation}\label{eq:PhiuvExpanded}
			\begin{aligned}
				\Psi_{N,L;u,v}(z,w;q)
				= &
				\sum_{h=0}^{\min\{\lfloor (N-u-v)/2\rfloor, L-v\}}
				\frac{(z^2w)^hq^{2h^2+2h(u+v)}(zwq^{2L+1};q)_{N-u-v-2h}}
				{(q^2;q^2)_h(z^2wq^2;q^2)_{u+v+h}(q;q)_{N-u-v-2h}}          \\
				&\times
				\frac{1}
				{(zq;q)_{N+u-v}(zwq;q)_{N-u+v}(q^2;q^2)_{L-v-h}(wq^2;q^2)_{L-u-h}}.
			\end{aligned}
		\end{equation}Then \((\alpha(z,w;q),\beta(z,w;q))\) is called  a \(B_2\) Bailey pair relative to \((z,w)\). 
	\end{definition}

	With the definition, our $B_2$ version of Bailey lemma can be stated as follows.
	
	\begin{lem}[$B_2$ Bailey  lemma]\label{lem:B2-pair-chain}
		If \((\alpha_{u,v}(z,w;q),\beta_{N,L}(z,w;q))\) is  a \(B_2\) Bailey pair relative to \((z,w)\), then so is \((\alpha_{u,v}'(z,w;q),\beta_{N,L}'(z,w;q))\), where 
		\begin{align*}
			&\alpha'_{u,v}(z,w;q)=z^{u+v}w^vq^{u^2+v^2}\alpha_{u,v}(z,w;q),\\[5pt]
			&\beta'_{N,L}(z,w;q)=
			\sum_{r=0}^{N}\sum_{\ell=0}^{L}
			\frac{z^r w^\ell q^{r^2-2r\ell+2\ell^2}}
			{(q;q)_{N-r}(q^2;q^2)_{L-\ell}}\beta_{r,\ell}(z,w;q).
		\end{align*}		 
	\end{lem}
	
	To construct this $B_2$ Bailey lemma, let us first introduce a linear operator consisting of a kernel function appearing in the next subsection  and find an invariant function under such an operator.

	\subsection{\texorpdfstring{The \(B_2\) Bailey chain}{The B2 Bailey chain}}
	
	We first treat  the case of $u=v=0$ in \(\Psi_{N,L;0,0}(z,w;q)\) in \eqref{eq:PhiuvExpanded}, which is denoted by $\Psi_{N,L}(z,w;q)$ as follows
	\begin{align}\label{eq:PsiExpanded}
		\Psi_{N,L}(z,w;q)
		=
		\frac{1}{(zq;q)_N(zwq;q)_{2L}}
		\sum_{\substack{0\le j\le L\\ 2j\le N}}
		\frac{
			(z^2w)^j q^{2j^2}
			(zwq^{N+1},zwq^{N+2};q^2)_{L-j}
		}{
			(q;q)_{N-2j}
			(q^2,z^2wq^2;q^2)_j
			(q^2,wq^2;q^2)_{L-j}
		},
	\end{align}
	where \(\Psi_{N,L}(z,w;q)=0\) if \(N<0\) or \(L<0\). 
	
	%The chain follows from a finite summation identity.
	For integers \(0\le r\le N\) and \(0\le \ell\le L\), denote the kernel function in Lemma \ref{lem:B2-pair-chain} by
	\begin{equation}\label{eq:kernel}
		\mathcal K_{N,L;r,\ell}(z,w;q)
		:=
		\frac{z^r w^\ell q^{r^2-2r\ell+2\ell^2}}
		{(q;q)_{N-r}(q^2;q^2)_{L-\ell}}.
	\end{equation}
	For a function \(F_{r,\ell}\) on \(\mathbb Z_{\ge0}^2\), by using the kernel function we define a linear operator as
	\begin{equation}\label{eq:Koperator}
		\mathscr{K}_{N,L}(z,w) \cdot F_{r,\ell}
		:=
		\sum_{r=0}^N\sum_{\ell=0}^L
		\mathcal{K}_{N,L;r,\ell}(z,w;q)F_{r,\ell}.
	\end{equation}
	
	\begin{thm}\label{B2lem}
		For all nonnegative integers $N,L$,
		\begin{equation}\label{eq:KPsi}
			\sum_{r=0}^N\sum_{\ell=0}^L
			\frac{z^r w^\ell q^{r^2-2r\ell+2\ell^2}}
			{(q;q)_{N-r}(q^2;q^2)_{L-\ell}}
			\Psi_{r,\ell}(z,w;q)
			=\Psi_{N,L}(z,w;q).
		\end{equation}
	\end{thm}
	
	This theorem shows \(\Psi_{N,L}(z,w;q)\) is fixed under the operator \(\mathscr{K}_{N,L}(z,w)\) and gives the \(B_2\) analogue of the elementary Bailey chain identity \cite{50year}.	
	As a comparison, Warnaar \cite{Warnaar2024}  gave  the  following $A_2$ Bailey  transformation  
	$$ \sum_{r=0}^n\sum_{s=0}^m
	\frac{z^r w^s q^{r^2 - rs + s^2}}{(q; q)_{n-r}(q; q)_{m-s}}
	\frac{(zwq; q)_{r+s}}{(q, zq, zwq; q)_r (q, wq, zwq; q)_s}
	=\frac{(zwq; q)_{n+m}}{(q, zq, zwq; q)_n (q, wq, zwq; q)_m}. $$
	
	Upon simplification, the relation \eqref{eq:PsiExpanded} can be written as
	\begin{align}\label{eq:PsiExpanded-2}
		\Psi_{N,L}(z,w;q) =
		\sum_{j\ge0}
		c_j(z,w;q)
		\mathcal A_{N-2j,L-j}(zq^{2j},w;q).
	\end{align}
	where the coefficients \(c_j(z,w;q)\) and the functions \(\mathcal A_{N,L}(z,w;q)\) are
	\begin{equation}\label{eq:cj}
		c_j(z,w;q):=
		\frac{(z^2w)^jq^{2j^2}}
		{(q^2,z^2wq^2;q^2)_j(zq,zwq;q)_{2j}},
	\end{equation}
	\begin{equation}\label{eq:Ablock}
		\mathcal A_{N,L}(z,w;q)
		:=
		\frac{(zwq^{2L+1};q)_N}
		{(q,zq,zwq;q)_N(q^2,wq^2;q^2)_L},
	\end{equation}
	and \(\mathcal A_{N,L}(z,w;q)=0\) if \(N<0\) or \(L<0\).

	To prove the above theorem, we need the next lemma to evaluate \(\mathscr K_{N,L}(z,w)\cdot\mathcal A_{r,\ell}(z,w;q)\) and give the convolution of the coefficients \(c_j(z,w;q)\) needed in \eqref{eq:PsiExpanded-2}.
	
	\begin{lem}\label{lem:block-transform}
		For nonnegative integers $N,L$,
		\begin{equation}\label{eq:block-transform}
			\mathscr{K}_{N,L}(z,w) \cdot \mathcal{A}_{r,\ell}(z,w;q)
			=
			\sum_{h\ge0}
			d_h(z,w;q)\,
			\mathcal A_{N-2h,L-h}(zq^{2h},w;q),
		\end{equation}
		where 
		\begin{equation}\label{eq:dh}
			d_h(z,w;q):=
			\frac{(z^2w)^hq^{2h^2}}
			{(q^2;q^2)_h(zq,zwq;q)_{2h}}.
		\end{equation}
		
	\end{lem}
	
	\begin{proof}
		By definition,
		\[ 	\begin{aligned}
			\mathscr{K}_{N,L}(z,w) \cdot \mathcal{A}_{r,\ell}(z,w;q)
			&=
			\sum_{r=0}^N\sum_{\ell=0}^L
			\frac{z^r w^\ell q^{r^2-2r\ell+2\ell^2}}
			{(q;q)_{N-r}(q^2;q^2)_{L-\ell}}             \frac{(zwq^{2\ell+1};q)_r}
			{(q,zq,zwq;q)_r(q^2,wq^2;q^2)_\ell} .
		\end{aligned} \]
		Write the sum over $r$ in the following form
		\[ 	\frac1{(q;q)_N}
		{}_2\phi_2\left[
		\begin{matrix}zwq^{2\ell+1},\ q^{-N}\\zwq,\ zq\end{matrix}
		;q,\ zq^{N-2\ell+1}\right]. \]
		Applying  Jackson's transformation formula \cite[III.4]{Basic}
		\[ 	{}_2\phi_2\left[
		\begin{matrix} a,\ c/b\\ c,\ az\end{matrix}
		;q,bz\right]
		=
		\frac{(z;q)_\infty}{(az;q)_\infty}
		{}_2\phi_1\left[
		\begin{matrix}a,\ b\\ c\end{matrix}
		;q,z\right],\]
		with
		\(
		a\mapsto q^{-N}, b\mapsto q^{-2\ell},
		c\mapsto zwq, z\mapsto zq^{N+1} 
		\), 
		it implies that 
		\begin{equation}\label{eq:SNL-intro}
			\mathscr{K}_{N,L}(z,w) \cdot \mathcal{A}_{r,\ell}(z,w;q)
			=
			\frac{1}{(q;q)_N(zq;q)_N}S_{N,L},
		\end{equation}
		where
		\begin{equation}\label{eq:SNL}
			S_{N,L}:=
			\sum_{\ell=0}^L
			\frac{w^\ell q^{2\ell^2}}
			{(q^2;q^2)_{L-\ell}(q^2,wq^2;q^2)_\ell}
			{}_2\phi_1\left[
			\begin{matrix}q^{-2\ell},\ q^{-N}\\zwq\end{matrix}
			;q,zq^{N+1}\right].
		\end{equation}

		To further simplify  \(S_{N,L}\), we first consider  Heine's transformation \cite[(III.3)]{Basic} in the following form
		\[
		\begin{aligned}
			&\frac{1}{(u;q^2)_\infty}
			{}_2\phi_1\left[
			\begin{matrix}q/x,\ q^2/x\\wq^2\end{matrix}
			;q^2,\frac{wx^2u}{q}\right]=
			\frac{1}{(wx^2u/q;q^2)_\infty}
			{}_2\phi_1\left[
			\begin{matrix}wx,\ wqx\\wq^2\end{matrix}
			;q^2,u\right].
		\end{aligned}
		\]
		Expanding the infinite products containing $u$  by the \(q\)-binomial theorem
		\cite[II.1]{Basic} and then comparing the coefficients of \(u^L\) on both sides of the above identity, and noting that 
		\[
		\left(\frac{wx^2}{q}\right)^\ell
		(q/x,q^2/x;q^2)_\ell
		=
		w^\ell q^{2\ell^2}(q^{-2\ell}x;q)_{2\ell},
		\]
		we are led to
		\begin{equation}\label{eq:finiteA}
			\begin{aligned}
				&\sum_{\ell=0}^{L}
				\frac{w^\ell q^{2\ell^2}(q^{-2\ell}x;q)_{2\ell}}
				{(q^2;q^2)_{L-\ell}(q^2,wq^2;q^2)_\ell}
				=
				\sum_{h=0}^{L}
				\frac{w^h q^{-h}x^{2h}(wx;q)_{2L-2h}}
				{(q^2;q^2)_h(q^2,wq^2;q^2)_{L-h}}.
			\end{aligned}
		\end{equation}
		Next, expanding the finite products containing $x$ on both sides of \eqref{eq:finiteA} by
		\[
		(q^{-m}x;q)_m
		=
		\sum_{j=0}^{m}
		\frac{(q^{-m};q)_j}{(q;q)_j}x^j
		\]
		and comparing the coefficients of \(x^j\) for \(j\geq0\), we derive that  
		\begin{equation}\label{eq:SNL-finite-kernel}
			\begin{aligned}
				&\sum_{\ell=0}^{L}
				\frac{w^\ell q^{2\ell^2}(q^{-2\ell};q)_j}
				{(q^2;q^2)_{L-\ell}(q^2,wq^2;q^2)_\ell(q;q)_j}
				=
				\sum_{h=0}^{\min\{\lfloor j/2\rfloor,L\}}
				\frac{(w/q)^h(q^{2h-2L};q)_{j-2h}
					(wq^{2L-2h})^{j-2h}}
				{(q^2;q^2)_h(q^2,wq^2;q^2)_{L-h}(q;q)_{j-2h}}.
			\end{aligned}
		\end{equation}
		
		We then expand the \({}_2\phi_1\) series in \eqref{eq:SNL} and apply 
		\eqref{eq:SNL-finite-kernel}. Interchanging the finite sums and
		setting \(j=2h+k\) gives
		\begin{align*}
			S_{N,L}
			={}&
			\sum_{h=0}^{\min\{\lfloor N/2\rfloor,L \}}
			\frac{(z^2w)^h q^{(2N+1)h}(q^{-N};q)_{2h}}
			{(zwq;q)_{2h}(q^2;q^2)_h(q^2,wq^2;q^2)_{L-h}}
			{}_2\phi_1\left[
			\begin{matrix}
				q^{2h-N},\ q^{2h-2L}\\
				zwq^{2h+1}
			\end{matrix}
			;q,zwq^{N+2L-2h+1}\right].
		\end{align*}
		The terminating \(q\)-Chu--Vandermonde summation \cite[(II.7)]{Basic} can be further applied  to
		evaluate the above $_2\phi_1$ series. Then
		\begin{equation}\label{eq:SNL-eval}
			S_{N,L}
			=
			\frac{(q;q)_N}{(zwq;q)_N}
			\sum_{h=0}^{\min\{\lfloor N/2\rfloor,L \}}
			\frac{(z^2w)^h q^{2h^2}(zwq^{2L+1};q)_{N-2h}}
			{(q^2;q^2)_h(q;q)_{N-2h}(q^2,wq^2;q^2)_{L-h}}.
		\end{equation}

		Combining \eqref{eq:SNL-intro} and \eqref{eq:SNL-eval}, we obtain
		\begin{equation}\label{eq:block-middle}
			\begin{aligned}
				&\mathscr{K}_{N,L}(z,w)\cdot\mathcal{A}_{r,\ell}(z,w;q)
				=
				\frac{1}{(zq,zwq;q)_N}
				\sum_{h=0}^{\min\{ \lfloor N/2\rfloor,L\}}
				\frac{(z^2w)^h q^{2h^2}(zwq^{2L+1};q)_{N-2h}}
				{(q^2;q^2)_h(q;q)_{N-2h}(q^2,wq^2;q^2)_{L-h}},
			\end{aligned}
		\end{equation}
		which proves \eqref{eq:block-transform} by noting that
		\[
		(zq,zwq;q)_{2h}
		(zq^{2h+1},zwq^{2h+1};q)_{N-2h}
		=(zq,zwq;q)_N.
		\]		
	\end{proof}
	
	%	\begin{lem}\label{lem:coeff-closure}
		
		Now, we are ready to prove Theorem ~\ref{B2lem}.

		\begin{proof}[Proof of Theorem~\ref{B2lem}]
			We first prove
			\begin{equation}\label{eq:coeff-closure}
				\sum_{j=0}^k
				c_j(z,w;q)(z^2w)^jq^{2j^2}
				d_{k-j}(zq^{2j},w;q)
				=c_k(z,w;q).
			\end{equation}
			Substituting the expressions \eqref{eq:cj} and \eqref{eq:dh}, and combining with
			\[
			(zq,zwq;q)_{2j}(zq^{2j+1},zwq^{2j+1};q)_{2k-2j}
			=(zq,zwq;q)_{2k},
			\]
			shows that \eqref{eq:coeff-closure} is equivalent to		
			\[ 			\sum_{j=0}^k
			\frac{(z^2w)^jq^{2j^2}}
			{(q^2;q^2)_j(z^2wq^2;q^2)_j(q^2;q^2)_{k-j}}
			=
			\frac{1}{(q^2;q^2)_k(z^2wq^2;q^2)_k}, \]
			which can be derived by the \(q\)-Chu--Vandermonde summation formula
			\cite[II.7]{Basic}. 
			%in the form
			%\[
			%	{}_2\phi_1\left[\begin{matrix}Q^{-k},b\\z^2wQ\end{matrix};Q,\frac{z^2wQ^{k+1}}b\right]
			%	=\frac{(z^2wQ/b;Q)_k}{(z^2wQ;Q)_k}.
			%	\]
			
			We next prove \eqref{eq:KPsi}. For \(0\le j\le\min(\lfloor N/2\rfloor,L)\), put
			\(F^{(j)}_{r,\ell}:=\mathcal A_{r-2j,\ell-j}(zq^{2j},w;q)\).
			Substitution of \eqref{eq:PsiExpanded-2} gives
			\[
			\mathscr K_{N,L}(z,w)\cdot\Psi_{r,\ell}(z,w;q)
			=\sum_{j\ge0}c_j(z,w;q)
			\mathscr K_{N,L}(z,w)\cdot F^{(j)}_{r,\ell}.
			\]
			For fixed \(j\), only terms with \(r\ge 2j\) and \(\ell\ge j\) contribute. Put
			$r=R+2j$ and $\ell=S+j$ in $\mathcal K$.  Then
			\[
			r^2-2r\ell+2\ell^2
			=R^2-2RS+2S^2+2jR+2j^2,
			\]
			and
			\[
			z^r w^\ell q^{r^2-2r\ell+2\ell^2}
			=(z^2w)^jq^{2j^2}(zq^{2j})^R w^S q^{R^2-2RS+2S^2}.
			\]
			Consequently, for each fixed \(j\),
			\begin{equation}\label{eq:shifted-block-action}
				\mathscr K_{N,L}(z,w)\cdot F^{(j)}_{r,\ell}
				=(z^2w)^jq^{2j^2}
				\mathscr K_{N-2j,L-j}(zq^{2j},w)
				\cdot\mathcal A_{R,S}(zq^{2j},w;q),
			\end{equation}
			where \(0\le R\le N-2j\) and \(0\le S\le L-j\)
			are the variables of the sum on the right-hand side.
			Applying Lemma~\ref{lem:block-transform} with
			\((N,L,z,w)\) replaced by \((N-2j,L-j,zq^{2j},w)\), and then summing over \(j\), gives
			\[
			\sum_{j,h\ge0}c_j(z,w;q)(z^2w)^jq^{2j^2}d_h(zq^{2j},w;q)
			\mathcal A_{N-2j-2h,L-j-h}(zq^{2j+2h},w;q).
			\]
			Substituting $k=j+h$ in the above expression, we find that the coefficient of
			$\mathcal A_{N-2k,L-k}(zq^{2k},w;q)$ is just the left-hand side of
			\eqref{eq:coeff-closure}, thereby it equals $c_k(z,w;q)$.  Therefore
			\[
			\mathscr K_{N,L}(z,w) \cdot\Psi_{r,\ell}(z,w;q)
			=\sum_{k\ge0}c_k(z,w;q)
			\mathcal A_{N-2k,L-k}(zq^{2k},w;q)
			=\Psi_{N,L}(z,w;q),
			\]
			which completes the proof. 
		\end{proof}

		\subsection{\texorpdfstring{The \(B_2\) Bailey lattice}{The B2 Bailey lattice}}
		
		The following relation on \(\Psi_{N,L}(z,w;q)\)  produces a $B_2$ Bailey lattice that permits  shifts in both \(z\) and \(w\).
		
		\begin{lem}\label{lem:Psirealtion}
			Let \(N,L\) be nonnegative integers, then
			\begin{align}\label{eq:Psirelation}
				&\Psi_{N,L}(z,w;q)
				=\Psi_{N,L}(z/q,w;q)
				-\frac{z}{(z;q)_2}\Psi_{N-1,L}(zq,wq^{-2};q)\\
				&\,+
				\frac{zw^2}{(w;q^2)_2(zw;q)_2}
				\Psi_{N-1,L-1}(z/q,wq^2;q)-
				\frac{z^4w^2}{(z;q)_2(zw;q)_2(z^2w;q^2)_2}
				\Psi_{N-2,L-1}(zq,w;q).\notag
			\end{align}
		\end{lem}
		
		\begin{proof}
			Write
			\[
			\Psi_{N,L}(z,w;q)=\sum_{j\ge0}\psi_j(N,L;z,w;q),
			\]
			where \(\psi_j\) is the \(j\)-th summand in \eqref{eq:PsiExpanded}, with
			\(\psi_j(N,L;z,w;q)=0\) unless \(N,L\ge0\) and
			\(0\le j\le\min(\lfloor N/2\rfloor,L)\).
			After shifting the index in the last sum of
			\eqref{eq:Psirelation}, denote
			\begin{align*}
				& \Delta_j =  - \psi_j(N, L; z, w;q)+\psi_j(N, L; z/q, w;q)+ \frac{zw^2}{(w; q^2)_2 (zw; q)_2} \psi_j(N - 1, L - 1; z/q, wq^2;q) \\
				&- \frac{z}{(z; q)_2} \psi_j(N - 1, L; zq, wq^{-2};q) - \frac{z^4 w^2}{(z; q)_2 (zw; q)_2 (z^2 w; q^2)_2} \psi_{j-1}(N - 2, L - 1; zq, w;q) .
			\end{align*}
			It remains to show that \(\sum_j\Delta_j=0\).
			Direct calculations imply that 
			\[ \Delta_j = Y_j \psi_j(N, L; z, w) - Y_{j+1} \psi_{j+1}(N, L; z, w),
			\]
			where
			\[ Y_j = \frac{q^{-2j}(1 - q^{2j})(1 - z^2 wq^{2j})}{(1 - z)(1 - zw)}. \]
			
			Now put \(M=\min(\lfloor N/2\rfloor,L)\). The telescoping sum is
			\[ \sum_{j=0}^M \Delta_j = \sum_{j=0}^M (Y_j \psi_j - Y_{j+1} \psi_{j+1}) = Y_0 \psi_0 - Y_{M+1} \psi_{M+1}. \]
			Since \(Y_0=0\) and \(\psi_{M+1}(N,L;z,w)=0\), the telescoping sum vanishes.
			This proves the lemma.
		\end{proof}
		
		We next introduce two more parameters \(U,V\) into \eqref{eq:Psirelation} by setting
		\begin{align}	\label{eq:deformation}
			&\Psi_{N,L}(U,V;z,w;q)
			:=\Psi_{N,L}(z/q,w;q)
			-\frac{Uz}{(z;q)_2}\Psi_{N-1,L}(zq,wq^{-2};q)\\
			&\,+
			\frac{UVzw^2}{(w;q^2)_2(zw;q)_2}
			\Psi_{N-1,L-1}(z/q,wq^2;q)-
			\frac{U^2Vz^4w^2}{(z;q)_2(zw;q)_2(z^2w;q^2)_2}
			\Psi_{N-2,L-1}(zq,w;q).\notag
		\end{align}
		It satisfies
		\[ 	\Psi_{N,L}(1,1;z,w;q)=\Psi_{N,L}(z,w;q). \]
		We also set \(\Psi_{N,L}(U,V;z,w;q)=0\) if \(N<0\) or \(L<0\).

		The deformed function satisfies the following chain and lattice identities.
		\begin{thm}\label{thm-chain-lattice}
			For nonnegative integers \(N,L\) and arbitrary parameters \(U,V\),
			\begin{subequations}
				\label{chain-lattice}
				\begin{align}
					&\qquad\sum_{r=0}^N\sum_{\ell=0}^L
					\mathcal K_{N,L;r,\ell}(z,w;q)\Psi_{r,\ell}(1,1;z,w;q)
					=\Psi_{N,L}(1,1;z,w;q)\label{chain-lattice:chain}\\
					&\text{and }\notag\\
					&\qquad\sum_{r=0}^N\sum_{\ell=0}^L
					\mathcal K_{N,L;r,\ell}(z/q,w;q)
					\Psi_{r,\ell}(U,V;z,w;q)=
					\Psi_{N,L}
					\bigl(Uz,Vw;z,w;q\bigr).\label{chain-lattice:lattice}
				\end{align}
			\end{subequations}
		\end{thm}
		\begin{proof}
			From Theorem~\ref{B2lem} and noting that 
			\(\Psi_{N,L}(1,1;z,w;q)=\Psi_{N,L}(z,w;q)\),  \eqref{chain-lattice:chain} holds directly. 
			To prove \eqref{chain-lattice:lattice}, it suffices to compare the coefficients
			of \(1,U,UV\) and \(U^2V\) on both sides.
			By the definition of $\mathcal{K}_{N,L;r,\ell}(z,w;q)$ as given in \eqref{eq:kernel}, it is easy to derive  the following shift relations for the kernel function:   
			\begin{subequations}
				\label{eq:3kernel}
				\begin{align}
					&\mathcal{K}_{N,L;r+1,\ell}(z/q,w;q) = z \mathcal{K}_{N-1,L;r,\ell}(zq,wq^{-2};q),\label{eq:3kernel-1}\\
					&
					\mathcal{K}_{N,L;r+1,\ell+1}(z/q,w;q) = zw \mathcal{K}_{N-1,L-1;r,\ell}(z/q,wq^2;q),\label{eq:3kernel-2}\\
					&
					\mathcal{K}_{N,L;r+2,\ell+1}(z/q,w;q) = z^2 w \mathcal{K}_{N-2,L-1;r,\ell}(zq,w;q).\label{eq:3kernel-3}
				\end{align}
			\end{subequations}
			
			We begin with the constant coefficient of the left-hand side of \eqref{chain-lattice:lattice}:
			\[ 	\sum_{r=0}^N \sum_{\ell=0}^L \mathcal K_{N,L;r,\ell}(z/q, w; q) \Psi_{r,\ell}(z/q,w;q). \]
			Applying Theorem~\ref{B2lem} with \((z,w)\mapsto(z/q,w)\), we obtain
			\[ \sum_{r=0}^N \sum_{\ell=0}^L \mathcal K_{N,L;r,\ell}(z/q, w; q) \Psi_{r,\ell}(z/q,w;q) = \Psi_{N,L}(z/q,w;q), \]
			which is exactly the constant term of  the right-hand side of \eqref{chain-lattice:lattice}. 
			
			The coefficient of \(U\) on the left-hand side of \eqref{chain-lattice:lattice} is
			\[
			-\frac{z}{(z; q)_2} \sum_{r=0}^{N} \sum_{\ell=0}^{L}\mathcal K_{N,L;r,\ell}(z/q, w; q) \Psi_{r-1,\ell}(zq,wq^{-2};q).
			\]
			Since
			$\Psi_{r-1,\ell}(zq,wq^{-2};q) = 0 \quad \text{if } r = 0$,
			we may replace  the summation index $r$ by \(r+1\). Thus, this coefficient equals
			\[
			-\frac{z}{(z; q)_2} \sum_{r=0}^{N-1} \sum_{\ell=0}^{L}\mathcal K_{N,L;r+1,\ell}(z/q, w; q) \Psi_{r,\ell}(zq,wq^{-2};q).
			\]
			Using the kernel relation \eqref{eq:3kernel-1}, we obtain
			\[
			-\frac{z}{(z; q)_2} \sum_{r=0}^{N-1} \sum_{\ell=0}^{L} z \mathcal K_{N-1,L;r,\ell}(zq, wq^{-2}; q) \Psi_{r,\ell}(zq,wq^{-2};q).
			\]
			Applying \eqref{chain-lattice:chain} with parameter substitution
			$(z, w) \mapsto (zq, wq^{-2}),$
			we get
			\begin{align}\label{U-coe}
				-\frac{z^2}{(z; q)_2} \Psi_{N-1,L}(zq,wq^{-2};q).
			\end{align}
			On the other hand, the right-hand side
			$\Psi_{N,L}(Uz,Vw;z,w;q)$	also  
			has the \(U\)-coefficient \eqref{U-coe}, which follows from the second term of \eqref{eq:deformation}.
			
			The coefficients of \( UV \), \(U^2V\) can be handled similarly by using  \eqref{eq:3kernel-2} and \eqref{eq:3kernel-3}, respectively, which completes  the proof.
		\end{proof}

		\subsection{The deformed $B_2$ chain and lattice}	
		Write
		\[
		r^2-2r\ell+2\ell^2=(r-\ell)^2+\ell^2.
		\]
		This form motivates the shift coordinates \(u=r-\ell\) and \(v=\ell\).
		For integers \(u,v\), the relation between  \(\Psi_{N,L;u,v}(z,w;q)\) and  $\Psi_{N,L}(z,w;q)$ is
		\begin{equation}\label{eq:PhiuvDef}
			\Psi_{N,L;u,v}(z,w;q)
			:=
			\frac{\Psi_{N-u-v,L-v}(zq^{2u},wq^{-2u+2v};q)}
			{(zq;q)_{2u}(zwq;q)_{2v}(wq^2;q^2)_{v-u}(z^2wq^2;q^2)_{u+v}}.
		\end{equation}

		Define the corresponding shifted deformation by
		\begin{equation}\label{eq:PsiUV}
			\Psi_{N,L;u,v}(U,V;z,w;q)
			:=
			\frac{
				\Psi_{N-u-v,L-v}(U,V;zq^{2u},wq^{-2u+2v};q)
			}{D_{u,v}(z,w)},
		\end{equation}
		where 
		\begin{equation}\label{D-formula}
			D_{u,v}(z,w):=(zq;q)_{2u}(zwq;q)_{2v}(wq^2;q^2)_{v-u}(z^2wq^2;q^2)_{u+v}.
		\end{equation}
		Both shifted functions are zero if \(N-u-v<0\) or \(L-v<0\).

		The shifted $B_2$ Bailey chain and lattice identities below provide the two iteration rules
		used in Theorems~\ref{thm:Wk} and~\ref{thm:2dim-result}.
		Each application of the chain contributes  the factor \(z^{u+v}w^vq^{u^2+v^2}\), while the lattice
		updates the deformation parameters and produces the linear terms in the exponents.
		
		\begin{thm}\label{thm:shifted-chain-lattice}
			For nonnegative integers \(N,L\), \((u,v)\in\mathscr C\), and arbitrary parameters \(U,V\),
			\begin{subequations}
				\label{chain-lattice-shift}
				\begin{align}
					&\sum_{r=0}^N\sum_{\ell=0}^L
					\mathcal K_{N,L;r,\ell}(z,w;q)\Psi_{r,\ell;u,v}(1,1;z,w;q)
					=
					z^{u+v}w^v q^{u^2+v^2}\Psi_{N,L;u,v}(1,1;z,w;q)\label{chain-lattice-shift:chain}\\
					&\text{and }\notag\\
					&\sum_{r=0}^N\sum_{\ell=0}^L
					\mathcal K_{N,L;r,\ell}(z/q,w;q)
					\Psi_{r,\ell;u,v}(U,V;z,w;q)\notag\\
					&\qquad\qquad=
					z^{u+v}w^v q^{u^2+v^2-u-v}
					\Psi_{N,L;u,v}					\bigl(Uzq^{2u},Vwq^{-2u+2v};z,w;q\bigr).\label{chain-lattice-shift:lattice}
				\end{align}
			\end{subequations}
		\end{thm}
		
		\begin{proof}
			If \(N<u+v\) or \(L<v\), both sides of each identity vanish.
			Otherwise, write
			\[
			r = R + u + v , \quad \ell = S + v .
			\]
			First compute the quadratic form:
			
			\[
			\begin{aligned}
				r^2 - 2r\ell + 2\ell^2 &= (R + u+v)^2 - 2(R + u+v)(S + v) + 2(S + v)^2 \\
				&= R^2 - 2RS + 2S^2 + (2(u+v) - 2v)R + (-2(u+v) + 4v)S \\
				&\quad + (u+v)^2 - 2v(u+v) + 2v^2.
			\end{aligned}
			\]
			Therefore,
			\[
			\mathcal{K}_{N,L;R+u+v,S+v}(z, w; q) = z^{u+v} w^v q^{u^2+v^2} \mathcal{K}_{N-u-v,L-v;R,S}(zq^{2u}, wq^{-2u+2v}; q).
			\]
			Similarly, if the kernel contains \(z/q\), then there is an additional factor
			\[
			(z/q)^{R+u+v} = z^{R+u+v} q^{-R-u-v}.
			\]
			The factor \(q^{-R}\) changes the first parameter of the shifted kernel from \(zq^{2u}\) to \(zq^{2u-1}\).
			Thus,
			\begin{align}\label{keruv-2}
				\mathcal{K}_{N,L;R+u+v,S+v}(z/q, w; q) = z^{u+v} w^v q^{u^2+v^2-u-v} \mathcal{K}_{N-u-v,L-v;R,S}(zq^{2u-1}, wq^{-2u+2v}; q).
			\end{align}
			
			Put
			\[
			Z=zq^{2u},\qquad T=wq^{-2u+2v}.
			\]
			By \eqref{eq:PsiUV},
			\[
			\Psi_{r,\ell;u,v}(1,1;z,w;q)
			=
			\frac{\Psi_{r-u-v,\ell-v}(1,1;Z,T;q)}{D_{u,v}(z,w)}.
			\]
			Hence the left-hand side of \eqref{chain-lattice-shift:chain} equals
			\[
			\frac1{D_{u,v}(z,w)}
			\sum_{R=0}^{N-u-v}\sum_{S=0}^{L-v}
			\mathcal K_{N,L;R+u+v,S+v}(z,w;q)
			\Psi_{R,S}(1,1;Z,T;q)=
			z^{u+v} w^v q^{u^2+v^2} \Psi_{N,L;u,v}(1,1;z,w;q).
			\]
			We hence prove \eqref{chain-lattice-shift:chain}.
			
			The left-hand side of \eqref{chain-lattice-shift:lattice}  equals
			\[
			\begin{aligned}
				&	\frac1{D_{u,v}(z,w)}\sum_{r=0}^N \sum_{\ell=0}^L \mathcal{K}_{N,L;r,\ell}(z/q, w; q) \Psi_{r-u-v,\ell-v}(U,V;Z,T;q)
				\\& =	\frac1{D_{u,v}(z,w)}
				\sum_{R=0}^{N-u-v} \sum_{S=0}^{L-v} \mathcal{K}_{N,L;R+u+v,S+v}(z/q, w; q) \Psi_{R,S}(U,V;Z,T;q).
			\end{aligned}
			\]
			With the relation \eqref{keruv-2}, we obtain
			\[
			\frac{z^{u+v} w^v q^{u^2+v^2-u-v} }{D_{u,v}(z,w)}\sum_{R=0}^{N-u-v} \sum_{S=0}^{L-v} \mathcal{K}_{N-u-v,L-v;R,S}(Z/q, T; q) \Psi_{R,S}(U,V;Z,T;q).
			\]
			By the unshifted lattice identity \eqref{chain-lattice:lattice}, the double sum equals
			\[
			\Psi_{N-u-v,L-v}(UZ,VT;Z,T;q).
			\]
			That is,
			\[
			\Psi_{N-u-v,L-v}(Uzq^{2u},Vwq^{-2u+2v};zq^{2u},wq^{-2u+2v};q).
			\]
			Dividing by \(D_{u,v}(z,w)\) and using \eqref{eq:PsiUV} proves \eqref{chain-lattice-shift:lattice}.
		\end{proof}

		\begin{proof}[Proof of Lemma \ref{lem:B2-pair-chain}]
			Substitute the defining relation for \(\beta_{r,\ell}(z,w;q)\) into the formula for
			\(\beta'_{N,L}(z,w;q)\). All sums are finite, so their order may be interchanged.
			Applying \eqref{chain-lattice-shift:chain} gives
			\[
			\begin{aligned}
				\beta'_{N,L}(z,w;q)
				&=\sum_{(u,v)\in\mathscr C}\alpha_{u,v}(z,w;q)
				\sum_{r=0}^N\sum_{\ell=0}^L
				\mathcal K_{N,L;r,\ell}(z,w;q)\Psi_{r,\ell;u,v}(z,w;q)\\
				&=\sum_{(u,v)\in\mathscr C}\Psi_{N,L;u,v}(z,w;q)
				z^{u+v}w^vq^{u^2+v^2}\alpha_{u,v}(z,w;q)\\
				&=\sum_{(u,v)\in\mathscr C}\Psi_{N,L;u,v}(z,w;q)\alpha'_{u,v}(z,w;q).
			\end{aligned}
			\]
			It coincides with the definition \ref{def:B2pair} of $B_2$ Bailey pair.
		\end{proof}
		
		\section{\texorpdfstring{Two \(B_2\) Bailey pairs and a character polynomial}{Two B2 Bailey pairs and a character polynomial}}\label{chap:root}
		
		In this section, we are mainly concerned with the construction of two $B_2$ Bailey pairs. 
		The first pair is supported on the diagonal parameter \(u=v\), while the second is supported on \((u,v)=(j-i,j+i)\) for integers \(j,i\ge0\), which are called diagonal and nondiagonal $B_2$ Bailey pairs, respectively. Their iterates involve a polynomial that we identify below as a normalized spinor character.

		\subsection{The diagonal $B_2$ Bailey pair}
		
		For \(u\ge0\), by defining  the coefficient \(C_u(z^2w;q)\) as follows
		\begin{equation}\label{eq:def-C}
			C_u(z^2w;q):=(-1)^u(z^2w)^uq^{u(3u-1)}
			\frac{1-z^2wq^{4u}}{1-z^2w}\frac{(z^2w;q^2)_u}{(q^2;q^2)_u},
		\end{equation}	
		we obtain  the first $B_2$ Bailey pair. 
		
		\begin{thm}[A diagonal $B_2$ Bailey pair]\label{thm:diagonal-seed}
			The sequences
			\begin{align}
				\alpha_{u,v}(z,w;q)&=
				\begin{cases}C_u(z^2w;q),&u=v\ge0,\\0,&\text{otherwise},\end{cases}  \label{1-Bailey-alpha}
				\\[2pt] \beta_{N,L}(z,w;q)&=\frac{(zwq^{2L+1};q)_N}
				{(q,zq,zwq;q)_N(q^2,wq^2;q^2)_L}:=A_{N,L}(z,w) \label{1-Bailey-beta}
			\end{align}
			form a \(B_2\) Bailey pair relative to \((z,w)\). Equivalently,		\begin{equation}\label{eq:diagonal-seed}			\sum_{j\ge0}C_j(z^2w;q)\Psi_{N,L;j,j}(z,w;q)
				=A_{N,L}(z,w).
			\end{equation}
		\end{thm}
		
		\begin{proof}
			For $u=v=j$, \eqref{eq:PhiuvExpanded} becomes
			\begin{equation}\label{eq:diagPhiExpanded}
				\begin{aligned}
					\Psi_{N,L;j,j}(z,w;q)
					&=
					\sum_{h\ge0}
					\frac{(z^2w)^hq^{2h^2+4jh}(zwq^{2L+1};q)_{N-2j-2h}}
					{(q^2;q^2)_h(z^2wq^2;q^2)_{2j+h}(q;q)_{N-2j-2h}} \\
					&\quad\times
					\frac{1}
					{(zq,zwq;q)_N(q^2;q^2)_{L-j-h}(wq^2;q^2)_{L-j-h}}.
				\end{aligned}
			\end{equation}
			Substituting \eqref{eq:diagPhiExpanded} into the left-hand side of
			\eqref{eq:diagonal-seed} and setting  $k=j+h$,  the left-hand  side equals
			\begin{equation}\label{eq:seed-after-k}
				\frac1{(zq,zwq;q)_N}
				\sum_{k\ge0}
				\frac{(z^2w)^kq^{2k^2}(zwq^{2L+1};q)_{N-2k}}
				{(q;q)_{N-2k}(q^2;q^2)_{L-k}(wq^2;q^2)_{L-k}}
				I_k,
			\end{equation}
			where
			\begin{align*}
				I_k &:=
				\sum_{j=0}^k
				\frac{(-1)^jq^{j(j-1)}(1-z^2wq^{4j})(z^2w;q^2)_j}
				{(1-z^2w)(q^2;q^2)_j(q^2;q^2)_{k-j}(z^2wq^2;q^2)_{k+j}}\\
				&=\frac{1}{(q^2,z^2wq^2;q^2)_k}\sum_{j=0}^k
				\frac{1-z^2wq^{4j}}{1-z^2w}
				\frac{(z^2w,q^{-2k};q^2)_j}{(q^2,z^2wq^{2k+2};q^2)_j}q^{2kj}\\
				&=\frac{1}{(q^2,z^2wq^2;q^2)_k}
				{}_4\phi_3\left[
				\begin{matrix}z^2w,\ q^2\sqrt{z^2w},\ -q^2\sqrt{z^2w},\ q^{-2k}\\
					\sqrt{z^2w},\ -\sqrt{z^2w},\ z^2wq^{2k+2}\end{matrix}
				;q^2,q^{2k}\right].
			\end{align*}
			Then by applying Jackson's terminating very-well-poised \( {}_6\phi_5 \) summation formula \eqref{eq:Jackson} with $q\mapsto q^2$, $a\mapsto z^2w$, \(c\mapsto q\sqrt{z^2w}\) and \(b\mapsto q\sqrt{z^2w}\),  it leads to 
			\[ 	I_k=\frac{(1;q^2)_k}{(q^2,q\sqrt{z^2w},q\sqrt{z^2w};q^2)_k}=\begin{cases}1,&k=0,\\0,&k>0.\end{cases} \]
			Consequently, in \eqref{eq:seed-after-k}, only the term with $k=0$
			remains, which leads to exactly $ A_{N,L}(z,w).$
		\end{proof}

		\subsection{The nondiagonal $B_2$ Bailey pair}
		
		First, to construct  the nondiagonal $B_2$ Bailey pair, we consider the following shifted form related to $D_{u,v}(z,w)$ \eqref{D-formula} and $A_{N,L}(z,w)$ as given by \eqref{1-Bailey-beta} 
		\begin{equation}\label{eq:BClosed}
			\begin{aligned}
				&	\mathcal B_{N,L;u,v}(z,w)
				:=
				\frac{ A_{N-u-v,L-v}(zq^{2u},wq^{-2u+2v})}{D_{u,v}(z,w)}\\
				&\quad =
				\frac{(zwq^{2L+1};q)_{N-u-v}}
				{(q;q)_{N-u-v}(zq;q)_{N+u-v}(zwq;q)_{N-u+v}}
				\frac1{(q^2;q^2)_{L-v}(wq^2;q^2)_{L-u}(z^2w q^2;q^2)_{u+v}}.
			\end{aligned}
		\end{equation}
		We show that $\mathcal B_{N,L;u,v}(z,w)$ can be expanded in terms of  $\Psi_{N,L;u,v}(z,w;q)$ which is given  by \eqref{eq:PhiuvExpanded}.
		
		\begin{prop}\label{prop:shifted-pair}
			Let \(N,L\) be nonnegative integers and let \(u,v\in\mathbb Z\) satisfy \(N-u-v\ge0\) and \(L-v\ge0\). Then
			\begin{equation}	\label{eq:BtoPhi}
				\mathcal B_{N,L;u,v}(z,w)
				=
				\sum_{j\ge0}C_j(z^2wq^{2u+2v};q)
				\Psi_{N,L;u+j,v+j}(z,w;q),
			\end{equation}
			where $C_j(z^2w;q)$ is defined as \eqref{eq:def-C}.
		\end{prop}
		
		\begin{proof}
			Applying  \eqref{eq:diagonal-seed} with \((N,L,z,w)\) replaced by \((N-u-v,L-v,zq^{2u},wq^{-2u+2v})\), respectively, we obtain that 
			\[ 	 
			A_{N-u-v,L-v}(zq^{2u},wq^{-2u+2v})
			=
			\sum_{j\ge0}C_j(z^2wq^{2u+2v};q)
			\Psi_{N-u-v,L-v;j,j}(zq^{2u},wq^{-2u+2v};q). \]
			Dividing both sides by \(D_{u,v}(z,w)\) gives
			\[ \mathcal B_{N,L;u,v}(z,w)= \sum_{j\ge0}C_j(z^2wq^{2u+2v};q)
			\frac{\Psi_{N-u-v,L-v;j,j}(zq^{2u},wq^{-2u+2v};q)}{ D_{u,v}(z,w)}.\]
			It is easy to show that 
			\begin{align*}
				&D_{j,j}(zq^{2u},wq^{-2u+2v})=(zq^{2u+1};q)_{2j}(zwq^{2v+1};q)_{2j}(z^2w q^{2u+2v+2};q^2)_{2j},\\
				&	D_{j,j}(zq^{2u},wq^{-2u+2v})D_{u,v}(z,w)=D_{u+j,v+j}(z,w).
			\end{align*}
			By using \eqref{eq:PhiuvDef}, it follows that 
			\begin{align*}
				\frac{\Psi_{N-u-v,L-v;j,j}(zq^{2u},wq^{-2u+2v};q)}{ D_{u,v}(z,w)}&=  \frac{\Psi_{N-(u+j)-(v+j), L-(v+j)}(zq^{2(u+j)},wq^{-2(u+j)+2(v+j)};q)}{D_{j,j}(zq^{2u},wq^{-2u+2v})D_{u,v}(z, w)}\\[5pt]
				&=
				\Psi_{N, L; u+j, v+j}(z,w;q),
			\end{align*}
			which completes the proof.
		\end{proof}
		
		Now set
		\[ 	u=-i,
		\qquad
		v=i,
		\qquad i\ge0. \]
		Then \(u+v=0\) and \eqref{eq:BClosed} gives
		\begin{equation}\label{eq:BminusH}
			\mathcal B_{N,L;-i,i}(z,w)
			=
			\frac{(zwq^{2L+1};q)_N}
			{(q;q)_N(zq;q)_{N-2i}(zwq;q)_{N+2i}(q^2;q^2)_{L-i}(wq^2;q^2)_{L+i}}.
		\end{equation}

		\begin{thm}[ A nondiagonal $B_2$ Bailey pair]\label{thm:two-index-pair}
			For \(N,L\ge0\),
			\begin{equation}\label{eq:RBlockDef}
				\sum_{i\ge0}C_i(w;q)\mathcal B_{N,L;-i,i}(z,w)=\frac{(z^2wq^{2N+1};q^2)_L}
				{(q,zq;q)_N(q^2;q^2)_L(zwq;q)_{2L}}
				:=\mathcal R_{N,L}(z,w),
			\end{equation}
			where \(\mathcal R_{N,L}\) is given by \eqref{eq:RClosed}.
			The resulting nondiagonal \(B_2\) Bailey pair is
			\[\begin{aligned}
				\alpha_{u,v}(z,w;q)&=
				\begin{cases}
					C_j(z^2w;q)C_i(w;q),&u=j-i,\ v=j+i,\quad j,i\in\mathbb Z_{\ge0},\\[5pt]
					0,&\text{otherwise},
				\end{cases}
				\\[2pt]\beta_{N,L}(z,w;q)&=\mathcal R_{N,L}(z,w).\end{aligned}
			\]
		\end{thm}
		\begin{proof}
			Using \eqref{eq:BminusH} and dividing the left-hand side of \eqref{eq:RBlockDef} by
			\[
			\frac{(zwq^{2L+1};q)_N}
			{(q,zq,zwq;q)_N(q^2,wq^2;q^2)_L},
			\]
			we are led to  the sum
			\begin{align*}
				L_{N,L}(z,w)
				&=
				\sum_{i\ge0}C_i(w;q)
				\frac{(zq;q)_N(zwq;q)_N(q^2;q^2)_L(wq^2;q^2)_L}
				{(zq;q)_{N-2i}(zwq;q)_{N+2i}(q^2;q^2)_{L-i}(wq^2;q^2)_{L+i}}\\[5pt]
				&=
				{}_6W_5\left(w; q^{-N}/z,q^{-N+1}/z,q^{-2L};q^2,z^2w q^{2N+2L+1}\right),
			\end{align*}
			which is derived by substituting into $C_i(w;q)$ as given by \eqref{eq:def-C} and then simplifying by the following relations  
			\[ \begin{aligned}
				&\frac{(zq; q)_N}{(zq; q)_{N-2i}} = z^{2i} q^{2iN+i-2i^2} (q^{-N}/z, q^{-N+1}/z; q^2)_i,\\
				&
				\frac{(q^2; q^2)_L}{(q^2; q^2)_{L-i}} = (-1)^i q^{2Li-i(i-1)} (q^{-2L}; q^2)_i,\\
				&
				\frac{(zwq; q)_N}{(zwq; q)_{N+2i}} = \frac{1}{(zwq^{N+1}, zwq^{N+2}; q^2)_i},\\
				&
				\frac{(wq^2; q^2)_L}{(wq^2; q^2)_{L+i}} = \frac{1}{(wq^{2L+2};q^2)_i}.
			\end{aligned}\]
			The terminating very-well-poised $_{6}\phi_{5}$ summation \eqref{eq:Jackson} gives
			\[ 	L_{N,L}(z,w)=
			\frac{(wq^2,z^2w q^{2N+1};q^2)_L}{(zwq^{N+2},zwq^{N+1};q^2)_L}. \]
			After substituting it into \eqref{eq:RBlockDef}, the factor \((wq^2;q^2)_L\) cancels, and note that 
			\[
			(zwq^{N+2},zwq^{N+1};q^2)_L=(zwq^{N+1};q)_{2L},
			\]
			which yields the right-hand side of  \eqref{eq:RBlockDef}.
			
			To generate the $B_2$ Bailey pair, set  \(u=-i\) and \(v=i\) in \eqref{eq:BtoPhi}, which gives
			\[ 	\mathcal B_{N,L;-i,i}(z,w)
			=
			\sum_{j\ge0}C_j(z^2w;q)\Psi_{N,L;j-i,j+i}(z,w;q). \]
			Therefore \eqref{eq:RBlockDef} becomes
			\begin{equation}		\label{eq:TwoDimPhiRoot}
				\mathcal R_{N,L}(z,w)
				=
				\sum_{j,i\ge0}C_j(z^2w;q)C_i(w;q)
				\Psi_{N,L;j-i,j+i}(z,w;q),
			\end{equation}
			which proves the stated pair relation.
		\end{proof}

		Note that the summation indices \(j,i\) in the nondiagonal
		\(B_2\) Bailey pair of Theorem~\ref{thm:two-index-pair}
		also have a root-system interpretation.
		The change of coordinates \(u=r-\ell\), \(v=\ell\)  gives
		\[
		r\alpha_1+\ell\alpha_2=v e_1+u e_2.
		\]
		For \((u,v)=(j-i,j+i)\), we have \(r=2j\), \(\ell=j+i\), and hence
		\[
		r\alpha_1+\ell\alpha_2
		=v e_1+u e_2 
		=j(e_1+e_2)+i(e_1-e_2).
		\]
		The vectors \(e_1+e_2=2\alpha_1+\alpha_2\) and 
		\(e_1-e_2=\alpha_2\) are the two positive long roots
		of  type \(B_2\), with the root system realization fixed
		in the Introduction.
		Thus \(j,i\) are the coefficients along these two
		positive long root directions.

		\subsection{The normalized spinor character polynomial}
		\label{subsec:spinor}

		Let  the complete homogeneous symmetric polynomial of degree
		\(a\) be given by \cite{Mac1995}
		\[
		h_a(X_1,X_2,\ldots, X_n)=\sum_{i_1+i_2+\ldots+i_n=a} X_1^{i_1} X_2^{i_2}\cdots  X_n^{i_n}
		\]
		where  $i_j\geq 0$ for all $j$ and set  \(h_0(X_1,X_2,\ldots, X_n)=1\) for convention. For every integer \(a\ge0\), define 
		\begin{align*}
			E_{a}(Z,T):=h_{a}(1,Z,ZT,Z^2T).
		\end{align*}
		Denote \(W=Z^2T\),   by the addition formula for complete homogeneous symmetric polynomials \cite[Chapter~I, \S2]{Mac1995},
		\[
		h_{a}(1,W,Z,ZT)=\sum_{r=0}^{a}h_{a-r}(1,W)h_r(Z,ZT).
		\]
		Then
		\begin{align}
			&E_{a}(Z,T)
			=\sum_{r=0}^{a}Z^r(1+T+\cdots+T^r)
			(1+W+\cdots+W^{a-r}).\label{eq:Ebranch}
		\end{align}
		From  the generating function 
		\begin{align}
			&\sum_{a\ge0}E_{a}(Z,T)x^{a}
			=\frac1{(1-x)(1-Zx)(1-ZTx)(1-Wx)},\label{eq:Egen}
		\end{align}
		it leads  to
		\begin{equation}\label{eq:def-E}
			E_{a}(Z,T)=\frac1{(1-Z)(1-ZT)}
			\left(\frac{1-W^{a+2}}{1-W}
			-Z^{a+1}\frac{1-T^{a+2}}{1-T}\right) 
		\end{equation}
		by using partial fraction decomposition of the generating function and extracting the coefficient of \(x^a\). Next, we give a Lie-algebraic characterization of  the polynomial $E_a(Z,T)$.

		%  For generic \(Z,T\), the four poles in \eqref{eq:Egen} are distinct, and
		%	\[
		%	\frac1{(1-x)(1-Zx)(1-ZTx)(1-Wx)}
		%	=\frac{A}{1-x}+\frac{B}{1-Zx}
		%	+\frac{C}{1-ZTx}+\frac{D}{1-Wx},
		%	\]
		%	where multiplication by the corresponding linear factor and evaluation
		%	at its zero gives
		%	\[
		%	\begin{aligned}
			%		A&=\frac1{(1-Z)(1-ZT)(1-W)},&
			%		B&=-\frac{Z}{(1-Z)(1-T)(1-ZT)},\\
			%		C&=\frac{ZT^2}{(1-Z)(1-T)(1-ZT)},&
			%		D&=-\frac{W^2}{(1-Z)(1-ZT)(1-W)}.
			%	\end{aligned}
		%	\]
		%	Here the expression for \(D\) uses \(W=Z^2T\).
		%	Extracting the coefficient of \(x^{a}\) yields
		%	\[
		%    E_{a}(Z,T)=A+BZ^{a}+C(ZT)^{a}+DW^{a},
		%   \]  which simplifies to
		%	\eqref{eq:def-E}. Since \(E_{a}(Z,T)\) is a polynomial, the apparent
		%	singularities in that expression are removable after cancellation.
		
		\begin{prop}[The normalized spinor character polynomial]
			\label{prop:spinor-E}
			For the simple roots \(\alpha_1=e_2\), \(\alpha_2=e_1-e_2\)
			of the complex simple Lie algebra
			\(\mathfrak{so}_5(\mathbb C)\) of type \(B_2\),
			let \(\omega_{\mathrm{sp}}=(e_1+e_2)/2\).
			Then, for every integer \(a\ge0\),
			\begin{equation}\label{eq:Echaracter}
				E_a(Z,T)=
				\left.
				e^{-a\omega_{\mathrm{sp}}}
				\operatorname{ch}V_{B_2}(a\omega_{\mathrm{sp}})
				\right|_{e^{-\alpha_1}=Z,\ e^{-\alpha_2}=T}.
			\end{equation}
		\end{prop}
		
		\begin{proof}
			Under the isomorphism
			\(\mathfrak{so}_5(\mathbb C)\cong\mathfrak{sp}_4(\mathbb C)\),
			the spin representation \(S=V_{B_2}(\omega_{\mathrm{sp}})\)
			corresponds to the standard four-dimensional symplectic representation \cite{Fulton}.
			Its \(a\)-th symmetric power is irreducible with highest weight
			\(a\omega_{\mathrm{sp}}\), and hence \cite[\S16.2 and \S18.2]{Fulton}
			\[
			\operatorname{Sym}^{a}S
			\cong V_{B_2}(a\omega_{\mathrm{sp}}).
			\]
			The weights of \(S\) are \(\frac12(\pm e_1\pm e_2)\),
			each with multiplicity one, so their normalized monomials
			under the stated specialization are \(1,Z,ZT,Z^2T\).
			The symmetric-power character formula
			\cite[Eq.~(6.1)]{Fulton} therefore gives
			\[
			\left.
			e^{-a\omega_{\mathrm{sp}}}
			\operatorname{ch}\operatorname{Sym}^{a}S
			\right|_{e^{-\alpha_1}=Z,\ e^{-\alpha_2}=T}
			=h_a(1,Z,ZT,Z^2T)
			=E_a(Z,T),
			\]
			which proves \eqref{eq:Echaracter}.
		\end{proof}

		The expansion \eqref{eq:Ebranch} also records the restriction to the
		long-root subalgebra. Indeed, the two positive long roots are
		\(\beta_+=e_1+e_2\) and \(\beta_-=e_1-e_2\), and they are orthogonal.
		The root spaces for \(\pm\beta_+\) and \(\pm\beta_-\), together with their coroots, form a subalgebra of type \(D_2=A_1\oplus A_1\).
		Write \(U_m\) for the irreducible \(A_1\)-module of highest weight \(m\),
		and use \(\boxtimes\) for the external tensor product. The two pairs of
		weights \(\pm\beta_+/2\) and \(\pm\beta_-/2\) give the following decomposition of \(S\) as a \(D_2\)-module: 
		\[
		S\mathord\downarrow_{D_2}
		\cong(U_1\boxtimes U_0)\oplus(U_0\boxtimes U_1).
		\]
		The standard decomposition \cite{Goodman}
		\[
		\operatorname{Sym}^{a}(A\oplus B)
		\cong\bigoplus_{r=0}^{a}
		\operatorname{Sym}^{a-r}A\otimes\operatorname{Sym}^rB,
		\]
		together with
		\(\operatorname{Sym}^m U_1\cong U_m\), yields
		\begin{equation}\label{eq:VB}
			V_{B_2}(a\omega_{\mathrm{sp}})\mathord\downarrow_{D_2}
			\cong\bigoplus_{r=0}^{a}U_{a-r}\boxtimes U_r.
		\end{equation}
		After normalization by the highest weight of $S$, the two pairs of weight monomials are \((1,W)\) and \((Z,ZT)\), so
		\eqref{eq:Ebranch} is precisely the character form of \eqref{eq:VB}.
		For example,
		\[
		E_0(Z,T)=1,\qquad E_1(Z,T)=1+Z+ZT+Z^2T,\qquad
		E_{a}(1,1)=\binom{a+3}{3}.
		\]
		
		At last, for the theta sums used  in the next section, we denote
		\begin{equation}\label{eq:defRh}
			R_{a}(Z,T):=(1-W)E_{a}(Z,T)
			=\sum_{r=0}^{a}Z^r(1+T+\cdots+T^r)(1-W^{a+1-r}).
		\end{equation}

		\section{Rogers--Ramanujan-type identities}\label{chap:results}
		
		In this section, we illustrate the iterative application of the diagonal and the nondiagonal  \(B_2\) Bailey pairs to derive the Rogers--Ramanujan type identities as given in   Theorems~\ref{thm:Wk} and ~\ref{thm:2dim-result}, respectively.
		
		Let 
		\begin{equation}\label{eq:Dinf}
			\mathscr D(z,w;q):=(q,zq,zwq;q)_\infty
			(q^2,wq^2,z^2wq^2;q^2)_\infty.
		\end{equation}
		We obtain the following limitation.
		
		\begin{lem}\label{lem:common-limit}
			Set  \(Z=zq^{2u}\) and \(T=wq^{-2u+2v}\), then for every
			integer \(a\ge0\),
			\begin{equation}\label{eq:common-limit}
				\lim_{N,L\to\infty}
				\Psi_{N,L;u,v}(Z^{a},T^{a};z,w;q)
				=\frac{E_{a}(Z,T)}{ \mathscr D(z,w;q)}.
			\end{equation}
			
		\end{lem}
		
		\begin{proof}
			Taking \(N,L\to\infty\) in \eqref{eq:PsiExpanded}, we obtain that 
			\begin{align*}
				\lim_{N,L\to\infty}
				\Psi_{N,L}(z,w;q)&=\frac{1}{(q,zq,zwq;q)_\infty(q^2,wq^2;q^2)_\infty}
				\sum_{j\ge0}\frac{(z^2w)^jq^{2j^2}}
				{(q^2,z^2wq^2;q^2)_j}\\
				&=\frac{1}{\mathscr D(z,w;q)},
			\end{align*}
			where the sum is given by using the   \(q\)-Gauss summation formula \eqref{qGausssum} with $q\mapsto q^2$, $a, b \to \infty$ and $c\mapsto z^2wq^2$.  
			
			Taking the limit $N,L\to \infty$ in \eqref{eq:PhiuvDef} and combining with \eqref{eq:deformation}, we obtain
			\begin{align*}
				\lim_{N,L\to\infty} &
				\Psi_{N,L;u,v}(Z^{a},T^{a};z,w;q) \\
				& = \frac{1}{D_{u,v}(z,w)\mathscr D(Z,T;q)}\left(\frac1{(1-Z)(1-ZT)(1-W)} -\frac{UZ}{(1-Z)(1-ZT)(1-T)}\right.\\
				&\quad +\left. \frac{UVZT^2}{(1-Z)(1-ZT)(1-T)}
				-\frac{U^2VW^2}{(1-Z)(1-ZT)(1-W)}\right)\\
				&=\frac{1}{D_{u,v}(z,w) \mathscr D(Z,T;q)} \frac1{(1-Z)(1-ZT)}
				\left(\frac{1-U^2VW^2}{1-W}
				-UZ\frac{1-VT^2}{1-T}\right),
			\end{align*}
			where \(U=Z^{a}\), \(V=T^{a}\) and   \(W=Z^2T\). Further applying 
			\eqref{eq:def-E}  and noting the following relation   
			\[
			D_{u,v}(z,w)\mathscr D(Z,T;q)=\mathscr D(z,w;q),
			\]
			we complete the proof of   \eqref{eq:common-limit}.
		\end{proof}

		\subsection{Proof of Theorem~\ref{thm:Wk}}
		
		By iteratively applying the $B_2$ Bailey chain and Bailey lattice as given in Theorem \ref{thm:shifted-chain-lattice} with the diagonal $B_2$ Bailey pairs as given in Theorem ~\ref{thm:diagonal-seed}, we are ready to prove the Rogers-Ramanujan type identity as given in Theorem~\ref{thm:Wk}. 
		
		\begin{proof}
			Fix \(k\ge1\) and \(0\le a\le k\). Put
			\(\lambda_0=N\), \(\mu_0=L\). Apply \(k-a\) iterations of \eqref{chain-lattice-shift:chain} to the
			diagonal pair of Theorem~\ref{thm:diagonal-seed}. Each step
			multiplies its \(j\)-th coefficient by \((z^2w)^jq^{2j^2}\). Thus
			\begin{equation}\label{eq:chain-s}
				\begin{aligned}
					&\sum_{\substack{N=\lambda_0\ge\lambda_1\ge\cdots\ge\lambda_{k-a}\ge0\\
							L=\mu_0\ge\mu_1\ge\cdots\ge\mu_{k-a}\ge0}}
					\prod_{i=1}^{k-a}
					\frac{z^{\lambda_i}w^{\mu_i}
						q^{\lambda_i^2-2\lambda_i\mu_i+2\mu_i^2}}
					{(q;q)_{\lambda_{i-1}-\lambda_i}(q^2;q^2)_{\mu_{i-1}-\mu_i}}
					A_{\lambda_{k-a},\mu_{k-a}}(z,w)\\
					&\qquad=
					\sum_{j\ge0}C_j(z^2w;q)(z^2w)^{(k-a)j}q^{2(k-a)j^2}
					\Psi_{N,L;j,j}(1,1;z,w;q).
				\end{aligned}
			\end{equation}
			Now apply the $B_2$ Bailey lattice \eqref{chain-lattice-shift:lattice}  \(a\) times. Together, these steps contribute the factor
			\[
			(z^2w)^{aj}q^{2aj^2-2aj},
			\]
			while the deformation parameters become
			\(((zq^{2j})^{a},w^{a})\). Consequently,
			\begin{equation}\label{eq:finiteTreeIter}
				\begin{aligned}
					&\sum_{\substack{N=\lambda_0\ge\lambda_1\ge\cdots\ge\lambda_k\ge0\\
							L=\mu_0\ge\mu_1\ge\cdots\ge\mu_k\ge0}}
					\prod_{i=1}^{k}
					\frac{z^{\lambda_i}w^{\mu_i}
						q^{\lambda_i^2-2\lambda_i\mu_i+2\mu_i^2-\chi(i\le a)\lambda_i}}
					{(q;q)_{\lambda_{i-1}-\lambda_i}(q^2;q^2)_{\mu_{i-1}-\mu_i}}
					A_{\lambda_k,\mu_k}(z,w)\\
					&\qquad=
					\sum_{j\ge0}C_j(z^2w;q)(z^2w)^{kj}q^{2kj^2-2aj}
					\Psi_{N,L;j,j}((zq^{2j})^{a},w^{a};z,w;q).
				\end{aligned}
			\end{equation}
			Multiplying the left-hand side of \eqref{eq:finiteTreeIter} by
			\((q;q)_\infty(q^2;q^2)_\infty\) and taking \(N,L\to\infty\) gives
			\begin{equation}\label{eq:F-def}
				\begin{aligned}
					\mathcal F_{k,a}(z,w):={}&
					\sum_{\substack{\lambda_1\ge\cdots\ge\lambda_k\ge0\\
							\mu_1\ge\cdots\ge\mu_k\ge0}}
					\frac{z^{\sum_{i=1}^k\lambda_i}w^{\sum_{i=1}^k\mu_i}
						q^{\sum_{i=1}^k(\lambda_i^2-2\lambda_i\mu_i+2\mu_i^2)
							-\sum_{i=1}^{a}\lambda_i}}
					{\prod_{i=1}^{k-1}(q;q)_{\lambda_i-\lambda_{i+1}}
						(q^2;q^2)_{\mu_i-\mu_{i+1}}} A_{\lambda_k,\mu_k}(z,w).
				\end{aligned}
			\end{equation}
			Set \(z^2w=q^2\). By Lemma~\ref{lem:common-limit}, taking the same limit \(N,L\to\infty\) on the right-hand side of 
			\eqref{eq:finiteTreeIter} gives
			\begin{equation}\label{eq:F-limit}
				\mathcal F_{k,a}(z,w)
				=\frac{(q;q)_\infty(q^2;q^2)_\infty}{\mathscr D(z,w;q)}
				\sum_{j\ge0}C_j(q^2;q)q^{2kj^2+2kj-2aj}
				E_{a}(zq^{2j},w).
			\end{equation}
			From \eqref{eq:def-C}, it follows that 
			\[
			C_j(q^2;q)=(-1)^jq^{3j^2+j}
			\frac{1-q^{4j+2}}{1-q^2}.
			\]
			Applying \eqref{eq:defRh}, the summand in \eqref{eq:F-limit} can be transformed into the following form
			\begin{equation}\label{eq:F-theta-sum}
				\begin{aligned}
					&\frac1{1-q^2}\sum_{r=0}^{a}z^r(1+w+\cdots+w^r)\\
					&\qquad\times\sum_{j\ge0}(-1)^j
					q^{(2k+3)j(j+1)-2(a+1-r)j}
					\bigl(1-q^{2(a+1-r)(2j+1)}\bigr).
				\end{aligned}
			\end{equation}
			The inner sum in
			\eqref{eq:F-theta-sum}  can be summed by the Jacobi triple product identity \eqref{eq:Jacobi}, denote
			\begin{equation}\label{eq-theta}
				(q^{2a+2},q^{4k+4-2a},q^{4k+6};q^{4k+6})_\infty:=\Theta_{a}^k.
			\end{equation} 	
			Noting that \(z^2w=q^2\), we have 			\begin{equation}\label{eq:FthetaCombination}
				\mathcal F_{k,a}(z,w)=
				\frac{\displaystyle\sum_{r=0}^{a}
					z^r(1+w+\cdots+w^r)\Theta_{a-r}^k}
				{(zq,zwq;q)_\infty(q^2, wq^2;q^2)_\infty}.
			\end{equation}
			
			Denote
			\begin{align}\label{eq:convo}
				G_{a}:=\sum_{r=0}^{a}z^r(1+w+\cdots+w^r)\Theta^k_{a-r}
				=\sum_{r=0}^{a} c_r\Theta^k_{a-r}.
			\end{align}
			It is easy to get that 
			\[
			\sum_{r\ge0}c_rx^r=\frac1{(1-zx)(1-zwx)}.
			\]
			By considering the generating functions for $G_a$ and $\Theta_a^k$ 
			\[
			G(x):=\sum_{a\ge0}G_{a}x^{a},\qquad
			\Theta^k(x):=\sum_{a\ge0}\Theta_{a}^kx^{a},
			\]
			from \eqref{eq:convo} we obtain that 
			\[
			G(x)=\frac{\Theta^k(x)}{(1-zx)(1-zwx)}.
			\]
			Hence
			\[
			\Theta^k(x)=(1-zx)(1-zwx)G(x).
			\]
			Comparing the coefficients of \(x^{a}\) on both sides, we obtain
			\begin{align}\label{eq:P-F}
				\Theta_{a}^k=G_{a}-z(1+w)G_{a-1}+z^2wG_{a-2},
				\qquad 0\le a\le k,
			\end{align}
			where \(G_{-1}=G_{-2}=0\).
			
			Dividing \eqref{eq:P-F} by ${(zq,zwq;q)_\infty(wq^2;q^2)_\infty(q^2;q^2)_\infty}$ on both sides, we obtain  
			that 
			\[ 	\frac{(q^{2a+2},q^{4k+4-2a},q^{4k+6};q^{4k+6})_\infty}
			{(zq,zwq;q)_\infty(q^2,wq^2;q^2)_\infty}= \mathcal F_{k,a}(z,w)-z(1+w)\mathcal F_{k,a-1}(z,w)+z^2w\mathcal F_{k,a-2}(z,w),\]
			where  \(\mathcal F_{k,-1}(z,w)=\mathcal F_{k,-2}(z,w)=0\). 
			Finally, substituting the expression \eqref{eq:F-def} of \(\mathcal F_{k,a}(z,w)\) into
			the above identity, we complete  the proof of  Theorem
			\ref{thm:Wk}. 			
		\end{proof}
		
		From Theorem \ref{thm:Wk}, we are now able to derive the multisum
		expression for a principally specialized \(A_1^{(1)}\)-character. 
		
		\begin{proof}[Proof of Corollary~\ref{cor:A1-specialization}]
			For integers \(\ell\ge 0\) and \(0\le b\le\ell\), let
			\(\Lambda=(\ell-b)\Lambda_0+b\Lambda_1\)   be the highest weight of \(A_1^{(1)}\)-module \(L(\Lambda)\) of level $\ell$. The principal specialization of \(\operatorname{ch}L(\Lambda) \) gives  \cite[Theorem~5.9]{Lepowsky1978} 
			\begin{equation}\label{eq:A1-general-ps}
				\left.e^{-\Lambda}\operatorname{ch}L(\Lambda)
				\right|_{e^{-\alpha_0}=e^{-\alpha_1}=p}
				=\frac{(p^{b+1},p^{\ell-b+1},p^{\ell+2};p^{\ell+2})_\infty}
				{(p;p)_\infty(p;p^2)_\infty}.
			\end{equation}
			See also \cite{Kac1990} and \cite[Section~4]{2024Remark}.
			With \(p=q^2\), \(\ell=2k+1\), and \(b=a\), Euler's identity
			\((p;p^2)_\infty^{-1}=(-p;p)_\infty\) gives
			\begin{equation}\label{eq:Xi}
				\Xi_{k,a}(q):=(-q^2;q^2)_\infty\frac{\Theta_a^k}{(q^2;q^2)_\infty}
				=\left.e^{-\Lambda}\operatorname{ch}L(\Lambda)
				\right|_{e^{-\alpha_0}=e^{-\alpha_1}=q^2},
			\end{equation}
			where  $\Theta_{a}^k$ is given as \eqref{eq-theta}.
			At \(z=1\) and \(w=q^2\), Theorem~\ref{thm:Wk} gives
			\begin{align*}
				&\sum_{\substack{
						\lambda_1\ge\cdots\ge\lambda_k\ge0\\
						\mu_1\ge\cdots\ge\mu_k\ge0}}
				\frac{
					q^{\sum_{i=1}^{k}
						(\lambda_i^2-2\lambda_i\mu_i+2\mu_i^2+2\mu_i)}
				}{
					\prod_{i=1}^{k-1}
					(q;q)_{\lambda_i-\lambda_{i+1}}
					(q^2;q^2)_{\mu_i-\mu_{i+1}}
				}
				\\
				&\qquad\times
				\frac{
					(q^{2\mu_k+3};q)_{\lambda_k}
					\left(
					q^{-S_a}
					-\chi(a\ge1)(1+q^2)q^{-S_{a-1}}
					+\chi(a\ge2)q^{2-S_{a-2}}
					\right)
				}{
					(q,q,q^3;q)_{\lambda_k}
					(q^2,q^4;q^2)_{\mu_k}
				}
				\\
				&=
				\frac{\Theta_a^k}{
					(q,q^3;q)_\infty
					(q^4;q^2)_\infty
					(q^2;q^2)_\infty
				}.
			\end{align*}
			Here \(S_m\) is the same as given in the Theorem \ref{thm:Wk}.
			Multiplying by
			\((q,q^3;q)_\infty(q^4;q^2)_\infty(-q^2;q^2)_\infty\)
			proves Corollary~\ref{cor:A1-specialization}. In particular, the theta
			modulus \(2k+3\), measured in powers of \(q^2\), corresponds to level
			\(2k+1\).
		\end{proof}
		
		\subsection{Proof of Theorem~\ref{thm:2dim-result}}
		\begin{proof}
			For  the nondiagonal $B_2$ Bailey  pair of Theorem~\ref{thm:two-index-pair}, set 
			\(u=j-i\), \(v=j+i\). The factors contributed by the  $B_2$ Bailey chain and lattice as given by Theorem \ref{thm:shifted-chain-lattice}  are 
			\[
			(z^2w)^jw^iq^{2j^2+2i^2},\qquad
			(z^2w)^jw^iq^{2j^2+2i^2-2j},
			\]
			respectively. By applying the $B_2$ Bailey chain \eqref{chain-lattice-shift:chain} \(k-a\) times and $B_2$ Bailey lattice  \eqref{chain-lattice-shift:lattice}  \(a\)  times, it leads to an identity with the left-hand side as follows 	\begin{equation}\label{eq:finite-kh-left}
				\begin{aligned}			&\sum_{\substack{N=\lambda_0\ge\lambda_1\ge\cdots\ge\lambda_k\ge0\\
							L=\mu_0\ge\mu_1\ge\cdots\ge\mu_k\ge0}}
					\prod_{i=1}^{k}
					\frac{z^{\lambda_i}w^{\mu_i}
						q^{\lambda_i^2-2\lambda_i\mu_i+2\mu_i^2-\chi(i\le a)\lambda_i}}
					{(q;q)_{\lambda_{i-1}-\lambda_i}(q^2;q^2)_{\mu_{i-1}-\mu_i}}
					\mathcal R_{\lambda_k,\mu_k}(z,w),
				\end{aligned}
			\end{equation}
			and right-hand side			\begin{equation}\label{eq:finite-kh-right}
				\begin{aligned}
					\sum_{j,i\ge0}{}&C_j(z^2w;q)C_i(w;q)(z^2w)^{kj}w^{ki}
					q^{2k(j^2+i^2)-2aj}\\
					&\times\Psi_{N,L;j-i,j+i}
					((zq^{2j-2i})^{a},(wq^{4i})^{a};z,w;q).
				\end{aligned}
			\end{equation}
			Take the limit as \(N,L\to\infty\) first for generic \(z,w\) and then
			specialize to \(w=q^2\), \(z^2=1\), so that \(z^2w=q^2\). Let
			\(\mathcal M_{k,a}(z;q)\) denote the multisum on the left-hand side of 
			\eqref{eq:2dim-result}. Multiplying \eqref{eq:finite-kh-left}  and \eqref{eq:finite-kh-right} by
			\((q;q)_\infty(q^2;q^2)_\infty\), taking \(N,L\to\infty\), and applying
			Lemma~\ref{lem:common-limit} gives
			\begin{equation}\label{eq:Dkh-def}
				\begin{aligned}
					\mathcal M_{k,a}(z;q)
					={}&\frac{(q;q)_\infty(q^2;q^2)_\infty}{\mathscr D(z,q^2;q)}
					\sum_{j,i\ge0}C_j(q^2;q)C_i(q^2;q)\\
					&\quad\times q^{2k(j^2+i^2)+2k(j+i)-2aj}
					E_{a}(zq^{2j-2i},q^{4i+2}).
				\end{aligned}
			\end{equation}
			%In this formula
			%\[
			%	Z=zq^{2j-2i},\qquad T=q^{4i+2},\qquad W=q^{4j+2}.
			%\]
			Using \((1-W)E_{a}(z,w)=R_{a}(z,w)\), combining    \(E_{a}(zq^{2j-2i},q^{4i+2})\) with the factor \(1-q^{4j+2}\) in
			\(C_j(q^2;q)\), it follows that 
			\begin{align*} 
				R_{a}(zq^{2j-2i},q^{4i+2})=\sum_{r=0}^{a}\sum_{d=0}^{r}
				z^rq^{2d+2jr+(4d-2r)i}
				\bigl(1-q^{2(a+1-r)(2j+1)}\bigr).
			\end{align*}
			The sum over \(d\) gives
			\[
			\sum_{d=0}^{r}q^{2d+(4d-2r)i}
			=q^{-2ri}\frac{1-q^{2(r+1)(2i+1)}}{1-q^{4i+2}},
			\]
			the denominator can cancel the factor \(1-q^{4i+2}\) in \(C_i(q^2;q)\).
			Thus the sum on the right of \eqref{eq:Dkh-def}  becomes
			\begin{equation}\label{eq:D-separated}
				\frac1{(1-q^2)^2}\sum_{r=0}^{a}z^r\,\Theta_{a-r}^k\,\Theta_r^k,
			\end{equation}
			where \(\Theta_r^k\) can be derived by using the Jacobi triple product identity  \eqref{eq:Jacobi}.

			Finally, combining
			\eqref{eq:Dkh-def} and \eqref{eq:D-separated} yields
			\[
			\mathcal M_{k,a}(z;q)
			=\frac{\displaystyle\sum_{r=0}^{a}z^r\Theta_{a-r}^k\Theta_r^k}
			{(zq,zq^3;q)_\infty(q^2;q^2)_\infty^2},
			\]
			as required.
		\end{proof}
		
		Setting \(z=1\) in $\mathcal M_{k,a}(z;q)$
		and substituting \eqref{eq:Xi} yields
		\begin{equation}\label{eq:double-A1-characters}
			\begin{aligned}
				&(q,q^3;q)_\infty(-q^2;q^2)_\infty^2\mathcal M_{k,a}(1;q)=\sum_{r=0}^{a}\Xi_{k,a-r}(q)\Xi_{k,r}(q).
			\end{aligned}
		\end{equation}
		Each term in the sum on the right-hand side is the normalized principal specialization of a
		character of \(A_1^{(1)}\oplus A_1^{(1)}\). The  two indices \(a-r\) and \(r\) in $\Xi$ are the same as those that occur in the finite branching rule \eqref{eq:VB}.
		
		\section{The CMPP partition conjectures}\label{chap:application} 
		
		In this section, we compare Theorem~\ref{thm:Wk} with the extremal CMPP products with the notations as given in 		Kanade,  Russell,  Tsuchioka, and  Warnaar's paper \cite{2024Remark}. 
		
		Fix
		nonnegative integers \(k_0,\ldots,k_n\). For an \(n\)-colored partition \(\lambda\), let
		\(f_i^{(c)}\) be the multiplicity of the part \(i\) of color \(c\), and put
		\[
		f_0^{(c)}=k_0\delta_{c,1},\qquad f_{-1}^{(c)}=k_c.
		\]
		Arrange the frequencies in the alternating \(2n\)-row array
		\(F_n(\lambda)\) as shown below. A path \((p_1,\ldots,p_{2n})\)
		starts from the bottom row, takes one entry from each row, and satisfies
		\[
		p_{2c-1}\in\{f_0^{(c)},f_2^{(c)},f_4^{(c)},\ldots\},\qquad
		p_{2c}\in\{f_{-1}^{(c)},f_1^{(c)},f_3^{(c)},\ldots\}.
		\]
		The part index changes by increasing or decreasing one  at each step, with no index
		smaller than \(-1\). Following \cite{CMPP,2024Remark}, we call
		\(\lambda\) a CMPP partition  of rank $n$ if every such path in its array \(F_n(\lambda)\) satisfies
		\[
		\sum_{i=1}^{2n}p_i\le k_0+k_1+\cdots+k_n,
		\]
		where the sum $ k_0+k_1+\cdots+k_n$ is called the level of the partition. Arrays of CMPP partitions have three types: there are families of $\mathcal A,\mathcal C$ and $\mathcal D$.
		Write \(\mathcal A_{k_0,\ldots,k_n}\) as the set of the type $\mathcal A$ CMPP partitions with given $(k_0,\ldots,k_n)$.
		The following diagram illustrates two paths for \(n=3\).
		\begin{center}
			\begin{tikzpicture}[
				x=0.92cm, y=0.88cm,
				baseline=(current bounding box.center),
				>=Stealth,
				every node/.style={font=\small, inner sep=1.2pt, outer sep=0pt},
				cthree/.style={text=green!45!black},
				ctwo/.style={text=blue},
				cone/.style={text=red}
				]
				
				\node (K3) at (0,5) {$k_3$};
				\node (Z4) at (1,4) {$0$};
				\node (K2) at (0,3) {$k_2$};
				\node (Z2) at (1,2) {$0$};
				\node (K1) at (0,1) {$k_1$};
				\node (K0) at (1,0) {$k_0$};
				
				\node[cthree] (A35) at (2,5) {$f_1^{(3)}$};
				\node[cthree] (A34) at (3,4) {$f_2^{(3)}$};
				\node[cthree] (B35) at (4,5) {$f_3^{(3)}$};
				\node[cthree] (B34) at (5,4) {$f_4^{(3)}$};
				\node[cthree] (C35) at (6,5) {$f_5^{(3)}$};
				\node[cthree] (C34) at (7,4) {$f_6^{(3)}$};
				\node[cthree] (D35) at (8,5) {$f_7^{(3)}$};
				\node[cthree] (D34) at (9,4) {$f_8^{(3)}$};
				\node[cthree] (E35) at (10,5) {$f_9^{(3)}$};
				\node[cthree]        at (11.1,5) {$\cdots$};
				
				\node[ctwo] (A23) at (2,3) {$f_1^{(2)}$};
				\node[ctwo] (A22) at (3,2) {$f_2^{(2)}$};
				\node[ctwo] (B23) at (4,3) {$f_3^{(2)}$};
				\node[ctwo] (B22) at (5,2) {$f_4^{(2)}$};
				\node[ctwo] (C23) at (6,3) {$f_5^{(2)}$};
				\node[ctwo] (C22) at (7,2) {$f_6^{(2)}$};
				\node[ctwo] (D23) at (8,3) {$f_7^{(2)}$};
				\node[ctwo] (D22) at (9,2) {$f_8^{(2)}$};
				\node[ctwo] (E23) at (10,3) {$f_9^{(2)}$};
				\node[ctwo]        at (11.1,3) {$\cdots$};
				
				\node[cone] (A11) at (2,1) {$f_1^{(1)}$};
				\node[cone] (A10) at (3,0) {$f_2^{(1)}$};
				\node[cone] (B11) at (4,1) {$f_3^{(1)}$};
				\node[cone] (B10) at (5,0) {$f_4^{(1)}$};
				\node[cone] (C11) at (6,1) {$f_5^{(1)}$};
				\node[cone] (C10) at (7,0) {$f_6^{(1)}$};
				\node[cone] (D11) at (8,1) {$f_7^{(1)}$};
				\node[cone] (D10) at (9,0) {$f_8^{(1)}$};
				\node[cone] (E11) at (10,1) {$f_9^{(1)}$};
				\node[cone]        at (11.1,1) {$\cdots$};
				
				\path[draw=black, ->, line width=0.38pt, shorten >=1pt, shorten <=1pt]
				(A10) edge (B11)
				(B11) edge (A22)
				(A22) edge (A23)
				(A23) edge (Z4)
				(Z4) edge (K3);
				
				\path[draw=black, ->, line width=0.38pt, shorten >=1pt, shorten <=1pt]
				(C10) edge (D11)
				(D11) edge (C22)
				(C22) edge (D23)
				(D23) edge (C34)
				(C34) edge (D35);
				
			\end{tikzpicture}
		\end{center}
		
		In {\cite{CMPP}}, Capparelli, Meurman, A. Primc and M. Primc proposed the following conjecture on CMPP partitions of type $\mathcal A$. 
		
		\begin{conj}[{\cite[Conjecture~4.1]{CMPP}}]\label{conj-A}
			Let \(n\ge1\), and let \(k_0,\ldots,k_n\) be nonnegative integers with sum \(k\). Then
			\begin{align*}
				&\sum_{\lambda \in \mathcal{A}_{k_0, \ldots, k_n}} q^{|\lambda|}
				= \frac{(q^{2k+2n+1}; q^{2k+2n+1})_\infty^n}{(q; q)_\infty^n}
				\prod_{i=1}^n \theta(q^{\kappa_i+n-i+1}; q^{2k+2n+1})\\
				&\qquad\qquad\qquad\times\prod_{1 \leq i < j \leq n} \theta(q^{\kappa_i-\kappa_j-i+j}, q^{\kappa_i+\kappa_j+2n-i-j+2}; q^{2k+2n+1}),
			\end{align*}
			where \( \kappa_i := k_i + \cdots + k_n \) for \( 1 \leq i \leq n \).
		\end{conj}
		When \(n=1\), the allowed paths on the above array reduce to Gordon's frequency conditions,
		\(f_i+f_{i+1}\le k_0+k_1\) for \(i\ge1\), and \(f_1\le k_1\),  see also \cite{gordon1961combinatorial}.
		
		The families \(\mathcal C\) and \(\mathcal D\) of CMPP partitions impose two additional constraints on the parity
		of a part \(i\) with color \(c\). For \(\mathcal C_{k_0,\ldots,k_n}\), there
		are \(2n+1\) colors and  \(i+c\)  must be even. For
		\(\mathcal D_{k_0,\ldots,k_n}\), there are \(2n-1\) colors and \(i+c\)  
		must be odd. Both of these two families have path bound   \(k_0+\cdots+k_n\). The
		boundary entries and admissible paths, including the single row for
		\(\mathcal D\) when \(n=1\), are given in \cite[Section~4]{2024Remark}, see also \cite{CMPP,Primc2024,D-K}.
		
		For CMPP partitions of type \(\mathcal C\), Capparelli, Meurman, Primc and Primc \cite{CMPP} proposed the following conjecture.
		
		\begin{conj}[{\cite{CMPP}}]\label{conj-C}
			Let \(n\ge1\), and let \(k_0,\ldots,k_n\) be nonnegative integers with sum \(\kappa\). Then
			\begin{align*}
				&\sum_{\lambda \in \mathcal{C}_{k_0, \ldots, k_n}} q^{|\lambda|}
				= \frac{(q^{\kappa  +n+1}; q^{2\kappa  +2n+2})_\infty (q^{2\kappa+2n+2};q^{2\kappa+2n+2})_\infty^{n}}{(q; q^2)_\infty (q; q)_{ \infty}^n}
				\prod_{i=1}^n \theta(q^{\kappa_i + n-i+1}; q^{\kappa  +n+1})\\
				&\qquad\qquad\times \prod_{1 \leq i < j \leq n} \theta(q^{\kappa_i - \kappa_j - i+j}, q^{\kappa_i + \kappa_j + 2n-i-j+2}; q^{2\kappa  +2n+2}),
			\end{align*}
			where \( \kappa_i := k_i + \cdots + k_n \) for \( 1 \leq i \leq n \).
		\end{conj}
		
		In \cite{Primc2024}, Primc   proposed the following conjecture  on CMPP partitions of type \(\mathcal D\), which is formulated by Kanade,  Russell,  Tsuchioka  and  Warnaar   in \cite{2024Remark}.

		\begin{conj}[{\cite{Primc2024}}]\label{conj-D}
			Let \(n\ge1\), and let \(k_0,\ldots,k_n\) be nonnegative integers with sum \(\kappa\). Then
			\[
			\sum_{\lambda \in \mathcal{D}_{k_0, \ldots, k_n}} q^{|\lambda|}
			= \frac{(q^{2\kappa  +2n}; q^{2\kappa  +2n})_\infty^n}{(q^2; q^2)_\infty (q; q)_\infty^{n-1}}
			\prod_{1 \leq i < j \leq n} \theta(q^{\kappa_i - \kappa_j - i+j}, q^{\kappa_i + \kappa_j + 2n - i - j + 1}; q^{2\kappa  +2n}),
			\]
			where \( \kappa_i := k_i + \cdots + k_n \) for \( 1 \leq i \leq n \).
		\end{conj}
		
		Recently, Yao proved  the above three conjectures for arbitrary boundary data
		using an interval model and finite transfer matrices
		\cite{YaoCMPP2026}. 
		Several cases of these conjectures are certified. At level one,
		Conjecture~\ref{conj-A} follows from the colored partition theorem of
		Jing, Misra and Savage \cite[Theorem~1.2]{JMS2001} with the parameter
		correspondence in \cite[Section~3]{2024Remark}. For \(0\le a\le n\), it gives
		\[ \sum_{\lambda \in \mathcal{A}_{0^a,1,0^{n-a}}} q^{|\lambda|}= \frac{(q^{2a+1}, q^{2n-2a+2}, q^{2n+3}; q^{2n+3})_\infty}{(q; q)_\infty}.\]
		For \(n=1\), Conjecture~\ref{conj-C} reduces to
		\[
		\sum_{\lambda \in \mathcal{C}_{k_0, k_1}} q^{|\lambda|}
		= \frac{(q^{k_0+1}, q^{k_1+1}, q^{k_0+k_1+2}; q^{k_0+k_1+2})_\infty}{(q; q^2)_\infty (q; q)_\infty}.
		\]
		The product is the principal specialization obtained by Lepowsky and
		Milne \cite[Theorem~5.9]{Lepowsky1978}. The corresponding partition
		identity follows from the colored partition model of Meurman and Primc
		\cite[Eqs.~(11.2.10) and~(11.2.11)]{MP1999} under the identification
		of the frequencies in \cite[Section~4]{2024Remark}.
		
		At level one, the product for type \(\mathcal C\) is
		\[
		\sum_{\lambda \in  \mathcal{C}_{0^a, 1, 0^{n-a}}} q^{|\lambda|}
		= \frac{(q^{2a+2}, q^{2n-2a+2}, q^{2n+4}; q^{2n+4})_\infty}{(q; q)_\infty}.
		\]
		Under the correspondence in \cite[Section~4]{2024Remark}, this is the
		even-modulus case of \cite[Theorem~1.2]{JMS2001}. The same theorem gives
		the level one product for type \(\mathcal D\),
		\[
		\sum_{\lambda \in \mathcal{D}_a^{(n)}} q^{|\lambda|}
		= \frac{(q^{2a+1}, q^{2n-2a+1}, q^{2n+2}; q^{2n+2})_\infty}{(q; q)_\infty},
		\]
		where \(\mathcal D_a^{(n)}=\mathcal D_{0^a,1,0^{n-a}}\).
		
		Let
		\(B_2^{a,k}(z,q)\) denote   both sides of 
		\eqref{eq:Wk}  with \(w=q^2/z^2\). As special cases of Theorem~\ref{thm:Wk}, we then  derive the following two   generating functions for CMPP partitions of type \( \mathcal A\)  with level  $k=1$ and type \( \mathcal C\)  with  rank $n=1$, which can be expressed in the form of multisums as given by \(B_2^{a,k}(z,q)\).

		\begin{thm}\label{cor:CMPP}
			Let \(n\ge1\), \(0\le j\le n\), and set
			\[ a_j=
			\begin{cases}
				2j, & 0\le j\le \lfloor n/2\rfloor,\\
				2n-2j+1, & \lfloor n/2\rfloor<j\le n,
			\end{cases} \]
			then
			\[ \sum_{\lambda\in \mathcal A_{0^{j},1,0^{n-j}}}q^{2|\lambda|} =(q,q^3;q)_\infty( q^4;q^2)_\infty B_2^{a_{j},n}(1,q).
			\]
			If \(k_0,k_1\) are nonnegative integers, \(k_0+k_1\ge3\) is odd,
			and \(k_0\le k_1-1\), then
			\[		\sum_{\lambda\in\mathcal C_{k_0,k_1}}q^{2|\lambda|}=
			\frac{(q,q^3;q)_\infty (q^4;q^2)_\infty}{(q^2;q^4)_\infty}
			B_2^{k_0,(k_0+k_1-1)/2}(1,q).
			\]
		\end{thm}
		\begin{proof}
			When \(z=1\) and \(w=q^2\), Theorem~\ref{thm:Wk} implies that 
			\[
			B_2^{a,k}(1,q)=
			\frac{\Theta_{a}^k}
			{(q,q^3;q)_\infty(q^4;q^2)_\infty(q^2;q^2)_\infty}.
			\]
			For the first identity, take \(k=n\) and \(a=a_{j}\). The two nontrivial
			theta arguments are \(q^{4j+2}\) and \(q^{4n-4j+4}\). Cancelling the displayed factors gives the first product
			above with \(q\) replaced by \(q^2\).
			For the second identity, take \(k=(k_0+k_1-1)/2\) and \(a=k_0\). The theta
			arguments are \(q^{2k_0+2}\), \(q^{2k_1+2}\), and
			\(q^{2(k_0+k_1+2)}\). 
		\end{proof}
		
		It is notable that the  products for the generating functions of the CMPP partitions  \(\mathcal C_{0^a,1,0^{n-a}}\) and
		\(\mathcal D_a^{(n)}\) have even moduli \(2n+4\) and \(2n+2\), respectively.
		Whereas the product in Theorem~\ref{thm:Wk}, written in the variable \(q^2\), has
		odd modulus \(2k+3\). Moreover, for Hall--Littlewood formulas conjectured for the
		extremal weights, see \cite[Conjectures~1.4 and~4.7]{2024Remark}. 
		
		The \(B_2\) Bailey method can also  be applied to confirm the four conjectural
		Andrews--Gordon-type sum--product identities stated after Conjecture~4.9 in \cite{2024Remark}, which are related to CMPP partitions of type  \(\mathcal C\)
		and \(\mathcal D\)  \cite{DS-KTRW4}.
		\par
		
		\section*{Acknowledgments}
		The authors would like to thank Ole Warnaar for valuable comments and suggestions 
		on the earlier version of this manuscript.
		This work was supported by the National Natural Science Foundation of China (Grant Nos.~12571351 and 12071235), the Tianjin Natural Science Foundation (Grant No.~24JCZDJC01390), and the Fundamental Research Funds for the Central Universities of China (No. 63261129, 63261210).

		\section*{Declaration of competing interest}
		The authors declare that they have no known competing financial interests or personal relationships that could have appeared to influence the work reported in this paper.

	\end{document}